\documentclass[12pt,a4paper]{article}

\usepackage[
	left=22.5mm,
	right=22.5mm,
	top=21mm,
	bottom=42mm
]{geometry}

\RequirePackage[T1]{fontenc}
\RequirePackage[utf8]{inputenc}
\RequirePackage[english]{babel}
\RequirePackage{amsmath, amsthm, amssymb}
\RequirePackage{enumitem}
\RequirePackage[normalem]{ulem}
\RequirePackage{tikz-cd}
\usetikzlibrary{babel}

\newtheoremstyle{styledItalic}
	{\topsep}%
	{\topsep}%
	{\itshape}%
	{}%
	{\bfseries}%
	{.}%
	{0.5em}%
	{\thmname{#1}\thmnumber{ #2}\thmnote{ (#3)}} %

\newtheoremstyle{styledRoman}
	{\topsep}
	{\topsep}
	{\normalfont}
	{}
	{\bfseries}
	{.}
	{0.5em}
	{\thmname{#1}\thmnumber{ #2}\thmnote{ (#3)}}

\theoremstyle{styledItalic}
\newtheorem{theorem}{Theorem}[section]
\newtheorem{proposition}[theorem]{Proposition}
\newtheorem{lemma}[theorem]{Lemma}
\newtheorem{corollary}[theorem]{Corollary}

\theoremstyle{styledRoman}
\newtheorem{definition}{Definition}[section]
\newtheorem{remark}{Remark}

\setlist[description]{font=\normalfont\bfseries}

\usepackage{cite}
\usepackage[colorlinks=true,allcolors=blue]{hyperref}
\hypersetup{pdftitle={On Characters of Curved DG-Algebras and Their Application to the Boutet de Monvel Algebra},pdfauthor={T. R. Khairullin and A. Yu. Savin}}
\makeatletter

\newcommand*{\jlo@Xint}[1]{%
	\mathchoice
		{\jlo@XXint\displaystyle\textstyle{#1}}%
		{\jlo@XXint\textstyle\scriptstyle{#1}}%
		{\jlo@XXint\scriptstyle\scriptscriptstyle{#1}}%
		{\jlo@XXint\scriptscriptstyle\scriptscriptstyle{#1}}%
	\int
}

\newcommand*{\jlo@XXint}[3]{{%
	\setbox0=\hbox{$#1{#2#3}{\int}$}%
	\vcenter{\hbox{$#2#3$}}\kern-.57\wd0
}}

\providecommand*{\fint}{}
\renewcommand*{\fint}{\jlo@Xint-}

\DeclareMathOperator{\Hom}{Hom}
\DeclareMathOperator{\End}{End}
\DeclareMathOperator{\tr}{tr}
\DeclareMathOperator{\Ch}{Ch}
\AtBeginDocument{%
	\providecommand*{\ch}{\operatorname{ch}}%
}

\newcommand{\CC}[1][\bullet]{CC^{#1}(\mathcal{A})}
\newcommand{\dra}{\Omega_{\text{dR}}}
\newcommand{\Td}{\widetilde{\operatorname{Td}}}
\newcommand{\cexp}[2][\theta]{e^{-s_{#2} #1}}

\newcommand{\proofstep}[1]{%
	\par\medskip\noindent
	\textbf{Step #1.}\enspace
}

\makeatother
\title{On Characters of Curved DG-Algebras and Their
	Application to the \mbox{Boutet de Monvel} Algebra}

\author{
	T.\,R.~Khairullin \qquad A.\,Yu.~Savin \\[5pt]
	{\small
		\href{mailto:tahir.khairullin@gmail.com}
		{\nolinkurl{tahir.khairullin@gmail.com}}
		\qquad\quad
		\href{mailto:antonsavin@mail.ru}
		{\nolinkurl{antonsavin@mail.ru}}
	} \\[8pt]
	{\normalsize Peoples' Friendship University of Russia (RUDN)} \\[2pt]
	{\normalsize Moscow, Russia}
}

\date{}

\begin{document}

\maketitle
\begin{abstract}
	We introduce characters of curved differential graded algebras by means of a JLO-type formula and compute their differential in the periodic cyclic complex. As consequences of the resulting identity, we recover Gorokhovsky's formula for the characters of generalized chains and derive a transgression formula describing their dependence on the choice of connection. We also introduce the notion of a generalized chain with coboundary and establish analogous formulas for its character. These constructions are applied to the symbol algebra of Boutet de Monvel operators on a compact manifold with boundary. We construct explicit periodic cyclic cocycles on this algebra and show that their cohomology classes are independent of the choice of connections. Finally, we construct a Todd class in periodic cyclic cohomology whose Chern--Connes pairing with $K$-theory classes yields the topological index of elliptic boundary value problems.
\end{abstract}

\begin{quote}
	\small
	\noindent\textbf{Keywords:}
	Periodic cyclic cohomology, curved DG-algebras,
	characteristic classes, transgression formulas,
	noncommutative geometry, Boutet de Monvel algebra,
	index theory.
	
	\smallskip
	
	\noindent\textbf{2020 MSC:}
	Primary 19D55; Secondary 16E45, 58J20, 58J32.
\end{quote}

\tableofcontents

\section*{Introduction}
\addcontentsline{toc}{section}{Introduction}

Connes' noncommutative geometry~\cite{Connes} provides methods for constructing topological invariants, in particular the topological indices of elliptic operators. One such construction uses the Chern--Connes pairing
\begin{equation} \label{eq:pairing1}
	\langle , \rangle: \mathrm{HP}^{\mathrm{odd}}(\mathcal{A}) \times K_{1} (\mathcal{A}) \longrightarrow \mathbb{C}
\end{equation}
where $\mathcal{A}$ is a unital algebra, $K_{1} (\mathcal{A})$ is the odd $K$-group generated by invertible elements in matrix algebras over $\mathcal{A}$, and $\mathrm{HP}^{\text{odd}}(\mathcal{A})$ is the odd periodic cyclic cohomology group. The latter is generated by cyclic cocycles, that is, finite sequences $\Phi$ of multilinear functionals on $\mathcal{A}$ satisfying conditions recalled below. A basic property of the pairing~\eqref{eq:pairing1} is its invariance under homotopies of the invertible element $a$.

In the theory of elliptic operators, one applies~\eqref{eq:pairing1} by taking $\mathcal{A}$ to be the symbol algebra of the operators under consideration. The principal symbol of an elliptic operator is then invertible and defines an element in $K_{1} (\mathcal{A})$. The topological index is then defined as the pairing~\eqref{eq:pairing1} of the symbol class with a suitable cyclic cocycle representing a class in $HP^{\text{odd}}(\mathcal{A})$. This approach requires explicit constructions of periodic cyclic cocycles on algebras. Connes showed in~\cite{Connes} that every cycle over an algebra has a character which is a periodic cyclic cocycle. The flatness condition in the axioms of a cycle, however, limits the applicability of this construction.

Gorokhovsky~\cite{Gorokhovsky} constructed periodic cyclic cocycles without imposing any restriction on the curvature. His approach uses generalized chains and cycles, whose characters are given by the JLO formula~\cite{JLO1988}. It has found applications to various problems in geometry and index theory~\cite{TuXu, Angel, SavinSternin, BenameurGorokhovskyLeichtnam, GorokhovskyErp, Perrot, BenameurHeitsch, SavinAbbas}.

Elliptic boundary value problems and their index theory play an important role in the theory of differential equations and its applications. The Boutet de Monvel algebra (see~\cite{Boutet, RempelSchulze, Grubb, Schrohe}) provides a general framework that includes classical boundary value problems. The symbol of an element in this algebra is a compatible pair consisting of an interior symbol and a boundary symbol. Index formulas for elliptic elements  were obtained both in $K$-theory~\cite{Grubb, Schrohe, MeloNestSchrohe, MeloSchickSchrohe} and in terms of differential forms~\cite{Fedosov}. Gorokhovsky's approach requires the existence of a graded trace, which poses a difficulty in the case of the algebra of boundary symbols. To the best of our knowledge, no index formula for elliptic boundary value problems in terms of periodic cyclic cohomology has appeared in the literature. In this paper, we set up the necessary algebraic framework and use it to construct classes whose Chern--Connes pairings with $K$-theory classes give the topological indices of elliptic boundary value problems. Let us briefly outline the paper and its main results.

Section~1 recalls the basic facts about the periodic cyclic (co)homology of associative algebras.

Section~2 starts with the definition of curved algebras and their morphisms (cf.~\cite{Posic}). A curved algebra is a triple $(\Omega, \nabla, \theta)$ modeled on the following example. The graded algebra $\Omega$ consists of differential forms on a smooth manifold with values in the endomorphisms of a vector bundle, and $\nabla$ is a connection on this algebra with curvature $\theta$. We define the character $\ch_{n}$ of an arbitrary curved algebra. Our main result, Theorem~\ref{th:character_bB_identity}, computes its differential in the periodic cyclic complex. We derive several corollaries for use in subsequent sections. In particular, we examine how the character depends on the choice of connection $\nabla$.

In Section~3 we show that, for generalized chains and cycles in the sense of Gorokhovsky~\cite{Gorokhovsky}, Theorem~\ref{th:character_bB_identity} directly yields the results of that paper. We also obtain a transgression formula for the characters of generalized chains as the connection varies.

Section~4 introduces a new algebraic object, a \textit{generalized chain with coboundary}. The term \textit{coboundary} indicates that to each such chain of dimension $n$ one can associate a generalized cycle of dimension $n+1$. In contrast, the \textit{boundary} of a generalized chain of dimension $n$ is a generalized cycle of dimension $n-1$ \cite{Gorokhovsky}. We define the character of a generalized chain with coboundary and apply Theorem~\ref{th:character_bB_identity} of Section~2 to compute its differential and derive a transgression formula for its variation under a change of the connection.

In Section~5 we apply the preceding results to the symbol algebra $\Sigma$ of Boutet de Monvel operators on a smooth manifold with boundary. After recalling the definition of the algebra, we construct a generalized chain over the algebra of interior symbols and a generalized chain with coboundary over the algebra of boundary symbols. We show that the sum of their characters defines a class in the periodic cyclic cohomology group $HP^{\text{odd}}(\Sigma)$ which does not depend on the choice of connection. In the flat case this formula recovers the class constructed in~\cite{BoltachevSavin}. Finally, we construct a Todd class in periodic cyclic cohomology whose Chern--Connes pairing with $K$-theory classes yields the topological index of elliptic boundary value problems as obtained by Fedosov~\cite{Fedosov}.

\section{Periodic cyclic (co)homology}
We begin by recalling the basic definitions of cyclic (co)homology. Throughout the paper, by an \textit{algebra} we mean an associative unital algebra over $\mathbb{C}$.

Let $\mathcal{A}$ be an algebra. For each $k \in \mathbb{Z}$ we put
\[
	CC_{k}(\mathcal{A}) =
	\begin{cases}
		\mathcal{A}^{\otimes(k+1)}, & k \geq 0, \\
		0, & k < 0.
	\end{cases}
\]
Then one has the Hochschild operator $b_{k}: CC_{k}(\mathcal{A}) \rightarrow CC_{k-1}(\mathcal{A})$ and the Connes operator $B_{k}: CC_{k}(\mathcal{A}) \rightarrow CC_{k+1}(\mathcal{A})$ (see~\cite{Loday, Connes}). In the degrees where they are nontrivial, these operators are given by
\begin{align*}
	b_{k} (a_{0} \otimes a_{1} \otimes \cdots \otimes a_{k}) &= \sum_{j=0}^{k-1} (-1)^{j} a_{0} \otimes \cdots \otimes a_{j} a_{j+1} \otimes \cdots \otimes a_{k} + (-1)^{k} a_{k}a_{0} \otimes a_{1} \otimes \cdots \otimes a_{k-1}, \\
	B_{k} (a_{0} \otimes a_{1} \otimes \cdots \otimes a_{k}) &= \sum_{j=0}^{k} (-1)^{jk}
	\Bigl(
		1_{\mathcal{A}} \otimes a_{j} \otimes \cdots \otimes a_{j-1} +
		(-1)^{k} a_{j-1} \otimes 1_{\mathcal{A}} \otimes a_{j} \otimes \cdots
	\Bigr),
\end{align*}
where $1_{\mathcal{A}}$ is the unit in $\mathcal{A}$ and the indices are taken modulo $k + 1$.

We generally omit the subscripts on $b$ and $B$, since they are determined by the degrees of the arguments. These operators satisfy the identities (see~\cite{Connes, Loday})
\[
	b^{2} = B^{2} = bB + Bb = 0.
\]
They thus define a double complex, part of which is shown below:
\begin{equation*}
\begin{tikzcd}
	& \cdots & \cdots & \cdots \\
    \cdots \arrow[r, "b"]
    & CC_{2}(\mathcal{A}) \arrow[r, "b"] \arrow[u, "B"]
    & CC_{1}(\mathcal{A}) \arrow[r, "b"] \arrow[u, "B"]
    & CC_{0}(\mathcal{A}) \arrow[u, "B"] \\    
	\cdots \arrow[r, "b"]
	& CC_{1}(\mathcal{A}) \arrow[r, "b"] \arrow[u, "B"]
    & CC_{0}(\mathcal{A}) \arrow[u, "B"]
    & \\
    \cdots \arrow[r, "b"]
    & CC_{0}(\mathcal{A}) \arrow[u, "B"]
    & &
\end{tikzcd}
\end{equation*}

Taking the total complex, we obtain the following $2$-periodic complex (see~\cite[\S~5.1]{Loday})
\begin{equation*}
\begin{tikzcd}
	\displaystyle\prod_{k \geq 0} CC_{2k}(\mathcal{A}) = CC_{\text{ev}}(\mathcal{A}) \arrow[r, shift left, "b+B"] & CC_{\text{odd}}(\mathcal{A}) \arrow[l, shift left, "b+B"] = \displaystyle\prod_{k \geq 0} CC_{2k + 1}(\mathcal{A}),
\end{tikzcd}
\end{equation*}
called the \textit{periodic cyclic chain complex} of $\mathcal{A}$. Its homology groups
\[
	HP_{\bullet}(\mathcal{A}) = H_{\bullet} (CC_{\text{ev/odd}} (\mathcal{A}), b + B)
\]
are called the \textit{periodic cyclic homology groups} of $\mathcal{A}$.

To define periodic cyclic cohomology, consider the dual spaces $\CC[k] = \Hom(CC_{k} (\mathcal{A}), \mathbb{C})$. The operators $b^{*}_{k}: \CC[k] \rightarrow \CC[k+1]$ and $B^{*}_{k}: \CC[k] \rightarrow \CC[k-1]$ dual to the Hochschild and Connes operators are given by
\[
	b^{*}_{k} \varphi = \varphi \circ b_{k+1},\qquad B^{*}_{k} \varphi = \varphi \circ B_{k-1}\qquad \forall \varphi \in \CC[k].
\]
They satisfy $(b^{*})^{2} = (B^{*})^{2} = b^{*} B^{*} + B^{*} b^{*} = 0$ and hence define a $2$-periodic complex
\begin{equation*}
\begin{tikzcd}[column sep=large]
	\mathop{\text{\Large$\oplus$}}\limits_{k \geq 0} \CC[2k] = \CC[\text{ev}] \arrow[r, shift left, "b^{*} + B^{*}"] & \CC[\text{odd}] \arrow[l, shift left, "b^{*} + B^{*}"] = \mathop{\text{\Large$\oplus$}}\limits_{k \geq 0} \CC[2k + 1],
\end{tikzcd}
\end{equation*}
called the \textit{periodic cyclic cochain complex} of $\mathcal{A}$. Its cohomology groups
\[
	HP^{\bullet}(\mathcal{A}) = H^{\bullet} (\CC[\text{ev/odd}], b^{*} + B^{*})
\]
are called the \textit{periodic cyclic cohomology groups} of $\mathcal{A}$.

\section{Curved algebras and their characters}
From now on we work in the category of graded algebras. All notions are understood in the graded sense. In particular, all commutators are graded commutators.

\begin{definition}[see~\cite{Posic}]
	A \textit{curved differential graded algebra}, henceforth called a \textit{curved algebra}, is a triple $(\Omega, \nabla, \theta)$ consisting of the following data:
	\begin{itemize}
		\item a $\mathbb{Z}_{+}$-graded algebra $\Omega = \mathop{\text{\Large$\oplus$}}\limits_{k \geq 0} \Omega^{k}$;
		
		\item a graded derivation (connection) $\nabla: \Omega^{\bullet} \rightarrow \Omega^{\bullet + 1}$ of degree $1$;
		
		\item an element $\theta \in \Omega^{2}$ (curvature) such that $\nabla\theta = 0$ and, for every $\omega \in \Omega$, one has $\nabla^{2} \omega = \theta\omega - \omega\theta = [\theta, \omega]$.
	\end{itemize}
\end{definition}

\begin{definition}
	A \textit{morphism} of curved algebras
	\[
		r: (\Omega_{0}, \nabla_{0}, \theta_{0}) \longrightarrow (\Omega_{1}, \nabla_{1}, \theta_{1})
	\]
	is a graded algebra homomorphism $r: \Omega_{0}^{\bullet} \rightarrow \Omega_{1}^{\bullet}$ of degree $0$ satisfying
	\[
		r\nabla_{0} = \nabla_{1} r,\qquad \theta_{1} = r (\theta_{0}).
	\]
	A morphism $r$ is called an \textit{epimorphism} if it is surjective.
\end{definition}

Given  elements $\omega_{1}, \ldots, \omega_{k} \in \Omega$, we define the formal series
\begin{equation*}
	\left\langle \omega_{1},\ldots, \omega_{k} \right\rangle = \int_{\Delta^{k}} \left( \cexp{0} \omega_{1} \cexp{1} \cdots \omega_{k} \cexp{k} \right) d\sigma_{\Delta^{k}} \in \prod_{n \geq 0} \Omega^{n},\quad\text{where } d\sigma_{\Delta^{k}} = ds_{1}\cdots ds_{k}.
\end{equation*}
The exponentials are understood as formal Maclaurin series, and integration over the standard $k$-simplex $\Delta^{k} = \left\{ (s_{0}, s_{1}, \ldots, s_{k}) \in \mathbb{R}_{\geq 0}^{k+1} \big| \sum s_{j} = 1 \right\}$ acts on the scalar coefficients. A direct computation shows that permutation of the simplex coordinates leaves the expression unchanged. Throughout the paper, the indices of the coordinates of a simplex are understood modulo the number of its vertices. We indicate each homogeneous component by a subscript denoting its degree:
\begin{equation*}
	\langle \omega_{1},\ldots, \omega_{k} \rangle
	=
	\sum_{n \geq 0}
		\langle \omega_{1}, \ldots, \omega_{k} \rangle_{n},\qquad
	\langle \omega_{1}, \ldots, \omega_{k} \rangle_{n} \in \Omega^{n}.
\end{equation*}
Since the curvature $\theta \in \Omega^{2}$ has positive degree, each homogeneous component contains only finitely many terms. In what follows we work exclusively with homogeneous components.

\begin{definition}
	Let $\mathcal{A}$ be an algebra, $(\Omega, \nabla, \theta)$ a curved algebra, and $\rho: \mathcal{A} \rightarrow \Omega^{0}$ a homomorphism. The \textit{character of the curved algebra} in degree $n$ is the sequence of maps
	\begin{equation*}
		\ch_{n} =
		\left\{
			\ch_{n}^{k} \in \Hom(CC_{k}(\mathcal{A}), \Omega^{n})
		\right\}_{k \geq 0}
	\end{equation*}
	whose components are given by the following JLO-type formula~\cite{JLO1988}
	\begin{equation} \label{eq:def_ch}
		\begin{aligned}
			\ch_{n}^{k}(a_{0} \otimes\cdots\otimes a_{k}) = &\left\langle \rho (a_{0}), \nabla (\rho (a_{1})),\ldots, \nabla (\rho (a_{k})) \right\rangle_{n} \\
			+ \sum_{j=1}^{k-1} (-1)^{j(k-1)} &\left\langle \nabla (\rho (a_{k-j+1})),\ldots, \rho (a_{0}),\ldots, \nabla (\rho (a_{k-j})) \right\rangle_{n} \\
			+ &\left\langle \nabla (\rho(a_{1})),\ldots, \nabla (\rho(a_{k})), \rho(a_{0}) \right\rangle_{n}.
		\end{aligned}
	\end{equation}
\end{definition}

\noindent For $k=0$ we set $\ch_{n}^{0}(a_{0}) = \langle \rho(a_{0}) \rangle_{n}$. If $k > n$ or $k \not\equiv n\pmod{2}$, formula~\eqref{eq:def_ch} gives the zero map.

\begin{remark}
	In~\eqref{eq:def_ch} the index $j$ specifies the position of $\rho(a_{0})$ inside the brackets $\langle \rangle_{n}$. The terms on the first and last lines correspond formally to $j=0$ and $j=k$, respectively. We display them separately here for clarity and include them in the sum below. Thus each term in~\eqref{eq:def_ch} is obtained from the preceding one by a signed cyclic permutation of the arguments inside the brackets $\langle\rangle_{n}$.
\end{remark}

\begin{remark}	
	Whenever there is no risk of confusion, we omit the homomorphism $\rho$ from the notation.
\end{remark}

\subsection{The fundamental identity}
\begin{theorem} \label{th:character_bB_identity}
	The character $\ch_{n}$ of the curved algebra $(\Omega, \nabla, \theta)$ satisfies the following identity of sequences of maps:
	\begin{equation} \label{eq:character_bB_identity}
		\ch_{n} \circ\ (b + B) = \nabla \ch_{n-1} -\ K_{n}.
	\end{equation}
	More explicitly, for every $k \in \mathbb{Z}$, we have the identity in $\Hom(CC_{k}(\mathcal{A}), \Omega^{n})$
	\[
		\ch_{n}^{k-1} \circ\ b + \ch_{n}^{k+1} \circ\ B = \nabla \ch_{n-1}^{k} -\ K_{n}^{k},
	\]
	where the maps $K_{n}^{k}$ are given by
	\begin{equation*}
		K_{n}^{k}(a_{0} \otimes\cdots\otimes a_{k}) = \sum_{j=0}^{k-1} (-1)^{(j+1)(k-1)} \left[ a_{k-j}, \left\langle \nabla a_{k-j+1},\ldots, a_{0},\ldots,\nabla a_{k-j-1} \right\rangle_{n} \right].
	\end{equation*}
\end{theorem}
\begin{remark}	
	Note that the maps $K_{n}^{k}$   are similar to the differential ${\rm\bf i}$ in \cite[Eq.~(2.3)]{GinzburgSchedler}.
\end{remark}

In the proof, we shall use the following elementary identities:
\begin{itemize}
	\item Let $f \in C(\overline{\mathbb{R}}^{n}_{+})$ and $g \in C(\overline{\mathbb{R}}^{n+1}_{+})$ be continuous functions, and let $\Delta^{n-1} \subset \overline{\mathbb{R}}^{n}_{+}$ and $\Delta^{n}\subset \overline{\mathbb{R}}^{n+1}_{+}$ be the standard simplices. Then
	\begin{equation} \label{eq:simplex_dim_decreasing}
			\int_{\Delta^{n}} f(s_{n} + s_{0}, s_{1},\ldots, s_{n-1})\ d\sigma_{\Delta^{n}} = \int_{\Delta^{n-1}} s_{0} f(s_{0}, s_{1},\ldots, s_{n-1})\ d\sigma_{\Delta^{n-1}},
	\end{equation}
	\begin{equation} \label{eq:simplex_dim_increasing}
			\int_{\Delta^{n-1}} \left( \int_{0}^{1} s_{0} g(\tau s_{0}, (1-\tau) s_{0}, s_{1},\ldots, s_{n-1})\ d\tau \right) d\sigma_{\Delta^{n-1}} = \int_{\Delta^{n}} g(s_{0},\ldots, s_{n})\ d\sigma_{\Delta^{n}}.
	\end{equation}
	These identities enable us to decrease and increase the dimension of the simplex of integration, respectively.
	
	\item \textbf{Duhamel's principle} (see~\cite{MathaiStevenson, Quillen1988}). Let $A$ be an algebra over $\mathbb{R}$ with a derivation $D: A \rightarrow A$, and let $a \in A$ be an element of this algebra. Then
	\begin{equation} \label{eq:duhamel_principle}
		D(e^{a}) = \int_{0}^{1} e^{\tau a} D(a) e^{(1-\tau) a} d\tau.
	\end{equation}
	Here the exponentials are expanded in Maclaurin series, and the identity holds in each homogeneous degree in the element $a$. Integration acts on the scalar coefficients.
\end{itemize}

\begin{proof}[Proof of Theorem~\ref{th:character_bB_identity}.]
	Throughout the proof, the indices of the elements $a_{j}$ are taken modulo $k+1$ and increase from left to right. We omit those parts of an expression that remain unchanged under the operation in question. The proof proceeds in three steps.

	\proofstep{1}
	We compute the second term on the left-hand side of~\eqref{eq:character_bB_identity}. Since $\nabla 1_{\Omega} = 0$, we obtain
	\begin{align}
		(\ch_{n}^{k+1} \circ\ B)(a_{0} \otimes\cdots\otimes a_{k}) &= \sum_{l=0}^{k} (-1)^{lk} \ch_{n}^{k+1}(1_{\mathcal{A}} \otimes a_{l} \otimes\, \cdots\, \otimes a_{l-1}) \nonumber \\
		&= \sum_{l=0}^{k} \sum_{j=0}^{k+1} (-1)^{(l-j)k} \left\langle \nabla a_{l-j},\ldots, 1_{\mathcal{A}}, \nabla a_{l},\ldots\right\rangle_{n}. \label{eq:pre_B_ch}
	\end{align}
	In the double sum,  $j$ gives the position of $1_{\mathcal{A}}$ inside the brackets $\langle \rangle_{n}$. We now transform each summand separately, writing out the terms for $1 \leq j \leq k+1$. The resulting equality will also hold for $j=0$.
	
	First, let us relabel the variables $s_{j}$ in the simplex integral so that the exponentials on either side of $1_{\mathcal{A}}$ involve the variables with indices $k+2$ and $0$. Then we decrease the dimension of the simplex using equality~\eqref{eq:simplex_dim_decreasing} and restore the original ordering of the indices:
	\begin{align*}
		&\int_{\Delta^{k+2}} \left( \cexp{k-j+2} \nabla a_{l-j}\, \cdots\, e^{-(s_{k+2} + s_{0}) \theta} \nabla a_{l}\, \cdots \right) d\sigma_{\Delta^{k+2}} \\
		= &\int_{\Delta^{k+1}} s_{0} \left( \cexp{k-j+2} \nabla a_{l-j}\, \cdots\, \cexp{0} \nabla a_{l}\, \cdots \right) d\sigma_{\Delta^{k+1}} \\
		= &\int_{\Delta^{k+1}} s_{j} \left( \cexp{0} \nabla a_{l-j} \, \cdots\, \cexp{j} \nabla a_{l}\, \cdots \right) d\sigma_{\Delta^{k+1}}.
	\end{align*}

	\noindent Substituting the last equality into the original sum~\eqref{eq:pre_B_ch}, we obtain
	\begin{equation} \label{eq:int_pre_B_ch}
		\ch_{n}^{k+1} \circ\ B = \sum_{l=0}^{k} \sum_{j=0}^{k+1} (-1)^{(l-j)k} \int_{\Delta^{k+1}} s_{j} \left( \cexp{0} \nabla a_{l-j} \, \cdots\, \cexp{j} \nabla a_{l}\, \cdots \right)_{n} d\sigma_{\Delta^{k+1}}.
	\end{equation}
	Consider the terms in the double sum on the right-hand side of~\eqref{eq:int_pre_B_ch} for which $l \equiv j\pmod{k+1}$, that is, those with $0 \leq j = l \leq k$ or $j=k+1, l=0$. Each such term is uniquely determined by the value of $j$, and their sum is equal to
	\begin{align*}
		\sum_{j=0}^{k+1} \int_{\Delta^{k+1}} s_{j} \left( \cexp{0} \nabla a_{0} \, \cdots\, \nabla a_{k} \cexp{k+1} \right)_{n} d\sigma_{\Delta^{k+1}} = \left\langle \nabla a_{0}, \ldots, \nabla a_{k} \right\rangle_{n}.
	\end{align*}
	Here we have taken the sum inside the integral and used the fact that the variables $s_{j}$ are simplex coordinates. The same argument for the other values of $m \equiv l - j\pmod{k+1}$ gives
	\begin{equation*}
		\sum_{j=0}^{k+1} (-1)^{(l-j)k} \int_{\Delta^{k+1}} s_{j} \left( \cexp{0} \nabla a_{m} \, \cdots\, \nabla a_{m-1} \cexp{k+1} \right)_{n} d\sigma_{\Delta^{k+1}} = (-1)^{mk} \left\langle \nabla a_{m}, \ldots, \nabla a_{m-1} \right\rangle_{n}.
	\end{equation*}
Substituting these expressions into~\eqref{eq:int_pre_B_ch}, we complete  the first step:
	\begin{equation*}
		(\ch_{n}^{k+1} \circ\ B)(a_{0} \otimes\, \cdots\, \otimes a_{k}) = \sum_{m=0}^{k} (-1)^{mk} \left\langle \nabla a_{m}, \ldots, \nabla a_{m-1} \right\rangle_{n}.
	\end{equation*}

	\noindent For future use in Step~3, we rewrite this identity as
	\begin{equation} \label{eq:B_ch}
		(\ch_{n}^{k+1} \circ\ B)(a_{0} \otimes\, \cdots\, \otimes a_{k}) = \sum_{j=0}^{k} (-1)^{jk} \left\langle \nabla a_{k-j+1}, \ldots, \nabla a_{k-j} \right\rangle_{n},
	\end{equation}
	by setting $m = k-j+1$ in the preceding formula.

	\proofstep{2}
	We now compute the term $\ch_{n}^{k-1} \circ\ b$. First, we represent the character~\eqref{eq:def_ch} as a sum
	\begin{equation*}
		\ch_{n}^{k-1} = \sum_{j=0}^{k-1} (-1)^{jk} \varphi_{j},
	\end{equation*}
	where the maps $\varphi_{j}$ are given by
	\begin{align*}
		\varphi_{0} (a_{0} \otimes\, \cdots\, \otimes a_{k-1}) &= \langle a_{0}, \ldots, \nabla a_{k-1} \rangle_{n}, \\
		\varphi_{j} (a_{0} \otimes\, \cdots\, \otimes a_{k-1}) &= \langle \nabla a_{k-j}, \ldots, a_{0}, \ldots, \nabla a_{k-j-1} \rangle_{n},\qquad 1 \leq j \leq k-2, \\
		\varphi_{k-1} (a_{0} \otimes\, \cdots\, \otimes a_{k-1}) &= \langle \nabla a_{1}, \ldots, \nabla a_{k-1}, a_{0} \rangle_{n}.
	\end{align*}
We then have
	\begin{equation} \label{eq:char_phi_b}
		\ch_{n}^{k-1} \circ\ b = \sum_{j=0}^{k-1} (-1)^{jk} \varphi_{j} \circ\ b,
	\end{equation}
	and each term on the right-hand side is given by
	\begin{align*}
		(\varphi_{j} \circ b) (a_{0} \otimes\, \cdots\, \otimes a_{k}) = &\int_{\Delta^{k}} \left( \cexp{0} \nabla a_{k-j+1}\, \cdots\, \cexp{j} (a_{0} a_{1}) \cexp{j+1}\, \cdots \right)_{n} d\sigma_{\Delta^{k}} \\
		+ \sum_{l=1}^{k-j-1} (-1)^{l} &\int_{\Delta^{k}} \left( \cexp{0} \nabla a_{k-j+1}\, \cdots\, a_{0}\, \cdots\, \cexp{l+j} \nabla (a_{l} a_{l + 1}) \cexp{l+j+1}\, \cdots \right)_{n} d\sigma_{\Delta^{k}} \\
		+ \sum_{l=k-j}^{k-1} (-1)^{l} &\int_{\Delta^{k}} \left( \cdots\, \cexp{l+j-k} \nabla(a_{l} a_{l+1}) \cexp{l+j-k+1}\, \cdots\, a_{0}\, \cdots\, \nabla a_{k-j-1} \cexp{k} \right)_{n} d\sigma_{\Delta^{k}} \\
		+ (-1)^{k} &\int_{\Delta^{k}} \left( \cexp{0} \nabla a_{k-j}\, \cdots\, \cexp{j} a_{k} a_{0}\, \cdots \right)_{n} d\sigma_{\Delta^{k}}.
	\end{align*}
Expanding the products in the integrands by the Leibniz rule gives
	\begin{align*}
		&\left( \cdots a_{0} \underline{a_{1} \cexp{j+1}} \nabla a_{2} \cdots \right) - \left( \cdots a_{0} \underline{\cexp{j+1} (a_{1}} \nabla a_{2} + \nabla a_{1} \uuline{a_{2}) \cexp{j+2}} \cdots \right) \\
		&+ \left(\cdots \nabla a_{1} \uuline{\cexp{j+2} (a_{2}} \nabla a_{3} + \nabla a_{2} a_{3}) \cdots \right) + \ldots \\
		&+ (-1)^{k-j-1} \left(\cdots (a_{k-j-1} \nabla a_{k-j} + \nabla a_{k-j-1} \uwave{a_{k-j}) \cexp{k}} \right) - (-1)^{k-j-1} \left(\cdots \nabla a_{k-j-1} \uwave{\cexp{k} a_{k-j}} \right) \\
		&+ (-1)^{k-j} \left( \uwave{\cexp{0} (a_{k-j}} \nabla a_{k-j+1} + \nabla a_{k-j} a_{k-j+1}) \cdots \right) - (-1)^{k-j} \left( \uwave{a_{k-j} \cexp{0}} \cdots \right) + \ldots \\
		&+ (-1)^{k-j} \left[ a_{k-j}, \cexp{0} \nabla a_{k-j+1} \cdots a_{0} \cdots \right].
	\end{align*}
	Here we have added the commutator on the last line and subtracted the terms in its expansion from the two preceding lines. Grouping the underlined terms and substituting back, we obtain
	\begin{align*}
		\varphi_{j} \circ b = \sum_{l=1}^{k-j} (-1)^{l-1} &\int_{\Delta^{k}} \left( \cexp{0} \nabla a_{k-j+1}\, \cdots\, a_{0}\, \cdots\, \nabla a_{l-1} \left[ a_{l},\cexp{j+l} \right] \nabla a_{l+1}\, \cdots \right)_{n} d\sigma_{\Delta^{k}} \\
		+ \sum_{l=k-j}^{k} (-1)^{l-1} &\int_{\Delta^{k}} \left(\cdots\, \nabla a_{l-1} \left[ a_{l}, \cexp{j + l - k} \right] \nabla a_{l+1} \, \cdots\, a_{0}\, \cdots\, \nabla a_{k-j-1} \cexp{k} \right)_{n} d\sigma_{\Delta^{k}} \\
		- (-1)^{k-j-1} &\left[a_{k-j}, \left\langle \nabla a_{k-j+1}, \ldots, a_{0}, \ldots, \nabla a_{k-j-1} \right\rangle_{n} \right].
	\end{align*}
 Applying Duhamel's principle~\eqref{eq:duhamel_principle} to the commutators gives us
	\begin{equation*}
		\left[ a_{l}, \cexp{m} \right] = \int_{0}^{1} e^{-\tau s_{m} \theta} [a_{l}, -s_{m} \theta] e^{-(1-\tau) s_{m} \theta}\ d\tau = s_{m} \int_{0}^{1} e^{-\tau s_{m} \theta} \left( \nabla^{2} a_{l} \right) e^{-(1-\tau) s_{m} \theta}\ d\tau.
	\end{equation*}
  Substituting these expressions and applying~\eqref{eq:simplex_dim_increasing} yields
	\begin{equation} \label{eq:b_phi}
	\begin{aligned}
		(\varphi_{j} \circ b) (a_{0} \otimes\, \cdots\, \otimes a_{k}) = \sum_{l=1}^{k-j} (-1)^{l-1} & \left\langle \nabla a_{k-j+1}, \ldots, a_{0}, \ldots, \nabla^{2} a_{l}, \ldots \right\rangle_{n} \\
		+ \sum_{l=k-j}^{k} (-1)^{l-1} &\left\langle \ldots, \nabla^{2} a_{l}, \ldots, a_{0}, \ldots, \nabla a_{k-j-1} \right\rangle_{n} \\
		- (-1)^{k-j-1} &\left[a_{k-j}, \left\langle \nabla a_{k-j+1}, \ldots, a_{0}, \ldots, \nabla a_{k-j-1} \right\rangle_{n} \right].
\end{aligned}
	\end{equation}

	\proofstep{3}
	\noindent Introduce the notation
	\begin{align*}
		R_{0} &= \sum_{l=1}^{k} (-1)^{l-1} \left\langle a_{0}, \ldots, \nabla^{2} a_{l}, \ldots \right\rangle_{n},& \\
		R_{j} &= \sum_{l=1}^{k-j} (-1)^{l-1} \left\langle \nabla a_{k-j+1}, \ldots, a_{0}, \ldots, \nabla^{2} a_{l}, \ldots \right\rangle_{n},& j = 1, \ldots, k-1, \\
		L_{j} &= \sum_{l=1}^{j+1} (-1)^{l-1} \left\langle \ldots, \nabla^{2} a_{k+l-j-1}, \ldots, a_{0}, \ldots, \nabla a_{k-j-1} \right\rangle_{n},& j = 0, \ldots, k-2, \\
		L_{k-1} &= \sum_{l=1}^{k} (-1)^{l-1} \left\langle \ldots, \nabla^{2} a_{l}, \ldots, a_{0} \right\rangle_{n}.&
	\end{align*}
	Thus in $L_{j}$ the arguments of the form $\nabla^{2} a_{l}$ lie to the left of $a_{0}$, and in $R_{j}$ they lie to its right. In this notation, substitution of~\eqref{eq:b_phi} into~\eqref{eq:char_phi_b} gives
	\begin{equation} \label{eq:pre_b_chb}
		(\ch_{n}^{k-1} \circ\ b)(a_{0}\otimes\, \cdots\, \otimes a_{k}) = \sum_{j=0}^{k-1} \left( (-1)^{(j+1)(k-1)} L_{j} + (-1)^{jk} R_{j} \right) - K_{n}^{k}.
	\end{equation}
 Setting $L_{-1} = R_{k} = 0$ and adding~\eqref{eq:pre_b_chb} and~\eqref{eq:B_ch}, we obtain
	\begin{equation} \label{eq:pre_bB_char_identity}
		\left[ \ch_{n} \circ\ (b + B) \right]^{k} = \sum_{j=0}^{k} (-1)^{jk} \left( (-1)^{j} L_{j-1} + R_{j} + \left\langle \nabla a_{k-j+1}, \ldots, \nabla a_{0}, \ldots \right\rangle_{n} \right) - K_{n}^{k}.
	\end{equation}
By the Leibniz rule and the identity $\nabla \theta = 0$, for every $j = 0, \ldots, k$ we have
	\begin{equation*}
		(-1)^{j} L_{j-1} + R_{j} + \left\langle \nabla a_{k-j+1}, \ldots, \nabla a_{0}, \ldots \right\rangle_{n} = (-1)^{j} \nabla \left\langle \nabla a_{k+1-j}, \ldots, a_{0}, \ldots \right\rangle_{n-1}.
	\end{equation*}
 Substitution into~\eqref{eq:pre_bB_char_identity}, together with~\eqref{eq:def_ch}, completes the proof:
	\begin{equation*}
		\left[ \ch_{n} \circ\ (b + B) \right]^{k} = \sum_{j=0}^{k} (-1)^{j(k-1)} \nabla \left\langle \nabla a_{k-j+1}, \ldots, a_{0}, \ldots \right\rangle_{n-1} -\ K_{n}^{k} = \nabla \ch_{n-1}^{k} -\ K_{n}^{k}.
	\end{equation*}
	\par\nobreak\vspace{-\belowdisplayskip}
\end{proof}

\subsection{Variation of the characters of curved algebras}
In this subsection, we deal with several curved algebras and therefore specify the algebra in each formula. For brevity, we denote each triple by its underlying graded algebra.

Let $(\Omega, \nabla, \theta)$ be a curved algebra and $\eta \in \Omega^{1}$ be an arbitrary element. A direct computation shows that the triple $\left( \Omega, \nabla_{\eta}, \theta_{\eta} \right)$, where
\[
	\nabla_{\eta} = \nabla + \operatorname{ad} \eta,\qquad \theta_{\eta} = \theta + \nabla\eta + \eta^{2} \in \Omega^{2},
\]
is also a curved algebra. Our aim is to compare their characters.

Consider the graded tensor product $\widehat{\Omega} = \dra \otimes \Omega$, where $\dra = \dra[0;1]$ is the algebra of differential forms on the interval $[0;1]$. On this tensor product we define the connection
\begin{align*}
	\widehat{\nabla}_{\eta}: \widehat{\Omega}^{\bullet} &\longrightarrow \widehat{\Omega}^{\bullet + 1} \\
	\alpha \otimes \omega &\longmapsto d_{t} \alpha \otimes \omega + (-1)^{\deg \alpha} (\alpha \otimes \nabla \omega + t\alpha \otimes [\eta, \omega]),
\end{align*}
where $d_{t}$ is the de Rham differential on $\dra$. A direct calculation shows that the triple $(\widehat{\Omega}, \widehat{\nabla}_{\eta}, \widehat{\theta}_{\eta})$ with the curvature
\[
	\widehat{\theta}_{\eta} = 1 \otimes \theta\ +\ t \otimes \nabla\eta\ +\ t^2 \otimes \eta^{2}\ +\ dt \otimes \eta \in \widehat{\Omega}^{2}
\]
is a curved algebra. We extend the given homomorphism $\rho: \mathcal{A} \rightarrow \Omega^{0}$ to a homomorphism
\[
	\widehat{\rho}: \mathcal{A} \longrightarrow \widehat{\Omega}^{0},
	\qquad
	\widetilde{\rho}(a) = 1 \otimes \rho(a).
\]

Consider now the graded algebra $\Omega_{t} = C^{\infty}([0; 1]) \otimes \Omega$ equipped with the connection and curvature given by
\[
	\nabla_{t\eta} = 1 \otimes \nabla + t \otimes \operatorname{ad}\eta,
	\qquad
	\theta_{t\eta} = 1 \otimes \theta + t \otimes \nabla\eta + t^{2} \otimes \eta^{2}.
\]
The triple $(\Omega_{t}, \nabla_{t\eta}, \theta_{t\eta})$ is a curved algebra. Evaluation at $t = 0$ and $t = 1$ gives the curved algebras $(\Omega, \nabla, \theta)$ and $(\Omega, \nabla_{\eta}, \theta_{\eta})$, respectively. We identify $\Omega_{t}$ with the corresponding graded subalgebra in $\widehat{\Omega}$. The connection $\nabla_{t\eta}$ also acts naturally on $\widehat{\Omega}$ as a graded derivation.

The decomposition
\[
	\widehat{\Omega} = \Omega_{t} \oplus (dt \otimes 1) \Omega_{t}
\]
gives rise to the projection onto the first summand
\[
	r_{t}: \widehat{\Omega} \longrightarrow \Omega_{t},
	\qquad
	r_{t} \left( \alpha + (dt \otimes 1) \beta \right) = \alpha.
\]
It is readily verified that $r_{t}$ is an epimorphism of curved algebras
\[
	r_{t}: (\widehat{\Omega}, \widehat{\nabla}_{\eta}, \widehat{\theta}_{\eta}) \longrightarrow (\Omega_{t}, \nabla_{t\eta}, \theta_{t\eta}).
\]

\begin{lemma} \label{lemma:hat_char_repr}
	The character of the curved algebra $(\widehat{\Omega}, \widehat{\nabla}_{\eta}, \widehat{\theta}_{\eta})$ admits the decomposition
	\begin{equation} \label{eq:hat_char_repr}
		\ch^{k}_{n} (\widehat{\Omega}) = \ch^{k}_{n} (\Omega_{t}) - (dt \otimes 1)\ \beta^{k},
	\end{equation}
	where $\beta^{k} = \sum \beta^{k}_{j}$ is the sum of the terms $\beta^{k}_{j} \in \Hom(CC_{k}(\mathcal{A}), \Omega_{t}^{n-1})$ given by
	\begin{align*}
		\beta^{k}_{0} &= \sum_{l=0}^{k} (-1)^{l(k-1)} \left\langle 1_{\dra} \otimes \eta, \nabla_{t\eta} a_{k-l+1}, \ldots, a_{0}, \ldots \right\rangle_{n-1}\\
		\beta^{k}_{k+1} &= \sum_{l=0}^{k} (-1)^{l(k-1)+k} \left\langle \nabla_{t\eta} a_{k-l+1}, \ldots, a_{0}, \ldots, 1_{\dra} \otimes \eta \right\rangle_{n-1},
	\end{align*}
	and, for $1 \leq j \leq k$,
	\begin{align*}
		\beta^{k}_{j}
		&= \sum_{l=0}^{j-1} (-1)^{l(k-1)+j-1} \left\langle \ldots, a_{0}, \ldots, 1_{\dra} \otimes \eta, \nabla_{t\eta} a_{j-l}, \ldots, \nabla_{t\eta} a_{k-l} \right\rangle_{n-1} \\
		&+ \sum_{l = j}^{k} (-1)^{l(k-1) + j} \left\langle \nabla_{t\eta} a_{k-l+1}, \ldots, \nabla_{t\eta} a_{k-l+j}, 1_{\dra} \otimes \eta, \ldots, a_{0}, \ldots\right\rangle_{n-1}.
	\end{align*}
\end{lemma}

\begin{remark}
	The terms $\beta^{k}_{j}$ admit a simple description. In each summand of the character formula~\eqref{eq:def_ch}, we  insert the element $1_{\dra} \otimes \eta$ in the $j$-th position, counting from zero, inside the angle brackets. Each odd argument preceding $1 \otimes \eta$ contributes an additional sign. Similar formulas involving graded traces can be found in~\cite{ConnesMoscovici1993, Gorokhovsky}.
\end{remark}

\begin{proof}
	For brevity we write $dt$ and $\eta$ for $dt \otimes 1_{\Omega}$ and $1_{\dra} \otimes \eta$, respectively. Using the above decomposition of $\widehat{\Omega}$, we  write the character $\ch_{n}^{k}(\widehat{\Omega})$ as
	\[
		\ch_{n}^{k} (\widehat{\Omega}) = \alpha^{k} - dt \cdot \beta^{k},
	\]
	where $\alpha^{k} \in \Hom(CC_{k}(\mathcal{A}), C^{\infty}([0;1]) \otimes \Omega^{n})$ and $\beta^{k} \in \Hom(CC_{k}(\mathcal{A}), C^{\infty}([0;1]) \otimes \Omega^{n})$. Moreover,
	\[
		\alpha^{k} = r_{t} \circ \ch_{n}^{k} (\widehat{\Omega}) = \ch_{n}^{k} (\Omega_{t}).
	\]
	
	To compute $\beta^{k}$, observe that $dt$ belongs to the \textit{graded center} of $\widehat{\Omega}$ and that $dt^{2} = 0$. It therefore suffices to expand the factors in the character formula~\eqref{eq:def_ch} into homogeneous terms and retain those containing $dt$ exactly once. Given $a \in \mathcal{A}$, we have
	\begin{equation*}
		\widehat{\nabla}_{\eta} (\widehat{\rho} (a)) = \widehat{\nabla}_{\eta} (1 \otimes \rho (a)) = 1 \otimes \nabla (\rho(a)) + t \otimes [\eta, \rho(a)] \in \dra^{0} \otimes \Omega^{1},
	\end{equation*}
	so the factor $dt$ can only come from the curvature. From the expression~$\widehat{\theta}_{\eta} = \theta_{t\eta} + dt \cdot \eta$ for the curvature, we obtain
	\begin{align*}
		\widehat{\theta}_{\eta}^{m} = \theta_{t\eta}^{m} + dt \cdot \sum_{l=0}^{m-1} \theta^{l}_{t\eta} \cdot \eta \cdot \theta^{m-l-1}_{t\eta} = \theta_{t\eta}^{m} + dt \cdot m! \sum_{l=0}^{m-1} \int_{0}^{1} \left( \frac{\tau^{l} \theta^{l}_{t\eta}}{l!} \cdot \eta \cdot \frac{(1-\tau)^{m-l-1} \theta^{m-l-1}_{t\eta}}{(m-l-1)!} \right) d\tau.
	\end{align*}
	These equalities still hold when $\widehat{\theta}_{\eta}$ (and hence both $\theta_{t\eta}$ and $\eta$) is multiplied by any scalar. The preceding identity gives the following expression for the exponential:
	\[
		e^{-s_{j}\widehat{\theta}_{\eta}} = e^{-s_{j}\theta_{t\eta}} -s_{j} dt \int_{0}^{1} \left( e^{-\tau s_{j} \theta_{t\eta}} \cdot \eta \cdot e^{-(1-\tau) s_{j} \theta_{t\eta}} \right) d\tau.
	\]
	
	Take one term of the character formula~\eqref{eq:def_ch} and substitute the expression just obtained for the exponential. The calculation is the same for every other term. Since $dt$ is nilpotent, we replace one exponential at a time by the integral term and use the term involving the curvature $\theta_{t\eta}$ for each of the remaining exponentials:
	\[
		(1 - r_{t}) \left\langle \widehat{\nabla}_{\eta} a_{k}, a_{0}, \ldots, \widehat{\nabla}_{\eta} a_{k-1} \right\rangle_{n} = (1 - r_{t})\int_{\Delta^{k+1}} \left( e^{-s_{0} \widehat{\theta}_{\eta}} (\widehat{\nabla}_{\eta} a_{k}) e^{-s_{1} \widehat{\theta}_{\eta}} a_{0} \cdots (\widehat{\nabla}_{\eta} a_{k-1}) e^{-s_{k+1} \widehat{\theta}_{\eta}} \right)_{n} d\sigma
	\]
	\begin{align*}
		= -\int_{\Delta^{k+1}} &s_{0} \left( dt \left( \int_{0}^{1} e^{-\tau s_{0}\theta_{t\eta}} \cdot \eta \cdot e^{-(1-\tau)s_{0}\theta_{t\eta}}\, d\tau \right) \nabla_{t\eta} a_{k} e^{-s_{1} \theta_{t\eta}} a_{0} \cdots \right)_{n} d\sigma_{\Delta^{k+1}} \\
		- \int_{\Delta^{k+1}} &s_{1} \left( e^{-s_{0} \theta_{t\eta}} \nabla_{t\eta} a_{k} \cdot dt \left( \int_{0}^{1} e^{-\tau s_{1} \theta_{t\eta}} \cdot \eta \cdot e^{-(1-\tau) s_{1}\theta_{t\eta}}\, d\tau \right) a_{0} \cdots \right)_{n} d\sigma_{\Delta^{k+1}} \\
		- \sum_{j=1}^{k-1} \int_{\Delta^{k+1}} &s_{j+1} \left( \cdots dt \left(\int_{0}^{1} e^{-\tau s_{j+1}\theta_{t\eta}} \cdot \eta \cdot e^{-(1-\tau) s_{j+1}\theta_{t\eta}}\, d\tau \right) \nabla_{t\eta} a_{j} \cdots \right)_{n} d\sigma_{\Delta^{k+1}} \\
		- \int_{\Delta^{k+1}} &s_{k+1} \left( \cdots \nabla_{t\eta} a_{k-1} \cdot dt \left( \int_{0}^{1} e^{-\tau s_{k+1}\theta_{t\eta}} \cdot \eta \cdot e^{-(1-\tau) s_{k+1}\theta_{t\eta}}\, d\tau \right) \right)_{n} d\sigma_{\Delta^{k+1}}.
	\end{align*}
Applying~\eqref{eq:simplex_dim_increasing} to each summand and factoring out $dt$, we get the following expression
	\begin{align*}
		 -dt \cdot &\left\langle \eta, \nabla_{t\eta} a_{k}, a_{0}, \ldots \right\rangle_{n-1} + dt \left\langle \nabla_{t\eta} a_{k}, \eta, a_{0}, \ldots \right\rangle_{n-1} \\
		- dt \cdot \sum_{j=1}^{k-1} (-1)^{j} &\left\langle \ldots, \eta, \nabla_{t\eta} a_{j}, \ldots \right\rangle_{n-1} - (-1)^{k} dt \left\langle \ldots, \nabla_{t\eta} a_{k-1}, \eta \right\rangle_{n-1},
	\end{align*}
	where the brackets $\langle \rangle_{n-1}$ are evaluated in $\Omega_{t}$. Factoring out the common minus sign and collecting the terms from the analogous identities with their respective signs gives~\eqref{eq:hat_char_repr}.
\end{proof}

\begin{corollary} \label{corol:var_ch_bB_identity}
	The character $\ch_{n}(\widehat{\Omega})$ of the curved algebra $(\widehat{\Omega}, \widehat{\nabla}_{\eta}, \widehat{\theta}_{\eta})$ satisfies
	\begin{align*}
		\ch_{n} (\widehat{\Omega}) \circ (b + B) = d_{t} \ch^{k}_{n-1} (\Omega_{t}) + \nabla_{t\eta} \ch_{n-1}^{k}(\widehat{\Omega}) - K_{n}^{k} (\widehat{\Omega}).
	\end{align*}
\end{corollary}

\begin{proof}
	Applying Theorem~\ref{th:character_bB_identity} to the decomposition~\eqref{eq:hat_char_repr} gives
	\begin{align*}
		\left[ \ch_{n}(\widehat{\Omega}) \circ (b + B) \right]^{k} &= \widehat{\nabla}_{\eta} \ch_{n-1}^{k}(\widehat{\Omega}) - K_{n}^{k} (\widehat{\Omega}) \\
		&= d_{t} \left( \ch^{k}_{n-1} (\Omega_{t}) - (dt \otimes 1)\ \beta^{k} \right) + \nabla_{t\eta} \ch_{n-1}^{k}(\widehat{\Omega}) - K_{n}^{k} (\widehat{\Omega}) \\
		&= d_{t} \ch^{k}_{n-1} (\Omega_{t}) + \nabla_{t\eta} \ch_{n-1}^{k}(\widehat{\Omega}) - K_{n}^{k} (\widehat{\Omega}).
	\end{align*}
\end{proof}

\section{Applications to generalized chains} \label{sec:gen_chain}
We begin by recalling the definitions of a generalized chain
and its character due to~Gorokhovsky~\cite{Gorokhovsky}.

\begin{definition} \label{def:generalized_chain}
	A \textit{generalized chain} $\mathcal{C}^{n}$ of dimension $n$ over an algebra $\mathcal{A}$ is the tuple consisting of the following objects:
	\begin{enumerate}[label=\arabic*)]
		\item curved algebras $(\Omega, \nabla, \theta)$ and $(\partial\Omega, \nabla', \theta')$ together with an epimorphism $r_{\partial}: (\Omega, \nabla, \theta) \twoheadrightarrow (\partial\Omega, \nabla', \theta')$;
		
		\item a homomorphism of algebras $\rho: \mathcal{A} \rightarrow \Omega^{0}$;
		
		\item a graded trace $\displaystyle{ \fint: \Omega^{n} \rightarrow \mathbb{C} }$ such that $\displaystyle{ \fint (\nabla \omega) = 0 }$ for all $\omega \in \Omega^{n-1} \cap \ker r_{\partial}$.
	\end{enumerate}
\end{definition}

If $\partial\Omega = 0$, we obtain the definition of a \textit{generalized cycle}. If in addition $\theta = 0$, then $\mathcal{C}^{n}$ is a cycle~\cite{Connes}. As shown in~\cite{Gorokhovsky}, the tuple
\[
	\partial\mathcal{C}^{n} = \left( \partial\Omega, \nabla', \theta', \rho' = r_{\partial} \circ \rho, \fint' \right),
\]
where 
\[
	\fint' \omega' = \fint (\nabla \omega),\qquad \forall \omega \in \Omega^{n-1}: r_{\partial} (\omega) = \omega',
\]
defines a generalized cycle of dimension $n-1$ over $\mathcal{A}$. It is called the \textit{boundary} of the generalized chain $\mathcal{C}^{n}$.

\begin{definition}
	The \textit{character of a generalized chain} $\mathcal{C}^{n}$ is the sequence of cochains $\Ch(\mathcal{C}^{n}) \in \CC[\text{ev/odd}]$ whose components $\Ch^{k}(\mathcal{C}^{n}) \in \CC[k]$ are given by
	\begin{equation} \label{expr:chain_character}
		\Ch^{k}(\mathcal{C}^{n})(a_{0}, \ldots, a_{k}) = \int_{\Delta^{k}} \fint \left( \rho(a_{0}) \cexp{0} (\nabla \rho(a_{1})) \cexp{1} \cdots\, (\nabla \rho(a_{k})) \cexp{k} \right)_{n} d\sigma_{\Delta^{k}}.
	\end{equation}
\end{definition}

The following theorem is the periodic version of
\cite[Theorem~2.1]{Gorokhovsky}.
\begin{theorem} \label{th:Gorokhovsky}
	The characters of a generalized chain $\mathcal{C}^{n}$ and its boundary $\partial\mathcal{C}^{n}$ satisfy
	\begin{equation*}
		(b^{*} + B^{*}) \Ch(\mathcal{C}^{n}) = \Ch(\partial\mathcal{C}^{n}).
	\end{equation*}
\end{theorem}

\noindent To deduce this theorem from Theorem~\ref{th:character_bB_identity},
we first prove the following
\begin{lemma} \label{lemma:ch_Ch_relation}
	Let $\mathcal{C}^{n}$ be a generalized chain and $(\Omega, \nabla, \theta)$ its curved algebra. Then for every $k \geq 0$ the following identity in $\CC[k]$ holds
	\begin{equation} \label{eq:Ch_ch_relation}
		\Ch^{k} (\mathcal{C}^{n}) = \fint \circ \ch_{n}^{k}(\Omega).
	\end{equation}
\end{lemma}

\begin{proof}
	Consider the right-hand side of~\eqref{eq:Ch_ch_relation}:
	\begin{equation} \label{eq:int_ch}
	\begin{aligned}
		\fint \ch_{n}^{k}(a_{0} \otimes \cdots \otimes a_{k}) =\, &\fint \left\langle a_{0}, \nabla a_{1}, \ldots, \nabla a_{k} \right\rangle_{n} \\
		+ \sum_{j=0}^{k-1} (-1)^{(j+1)(k-1)} &\fint \left\langle \nabla a_{k-j}, \ldots, a_{0}, \ldots, \nabla a_{k-j-1} \right\rangle_{n}.
	\end{aligned}
	\end{equation}
	By the definition of the brackets $\langle\rangle_{n}$ and the trace property of $\fint$, we   cyclically permute the factors in each summand so that the integrand starts  with $a_{0}$. We then reduce the dimension of the simplex of integration using~\eqref{eq:simplex_dim_decreasing} and restore the original ordering of the simplex coordinates:
	\begin{align*}
		&(-1)^{(j+1)(k-1)} \fint \left\langle \nabla a_{k-j}, \ldots, a_{0}, \ldots, \nabla a_{k-j-1} \right\rangle_{n} \\
		&= \int_{\Delta^{k+1}} \fint \left( a_{0} \cexp{j + 2}\, \cdots\, e^{-(s_{k+1} + s_{0}) \theta} \nabla a_{k-j}\, \cdots \right)_{n} d\sigma_{\Delta^{k+1}} \\
		&= \int_{\Delta^{k}} s_{0} \fint \left( a_{0} \cexp{j + 2}\, \cdots\, \cexp{0} \nabla a_{k-j}\, \cdots \right)_{n} d\sigma_{\Delta^{k}} \\
		&= \int_{\Delta^{k}} s_{k-j-1} \fint \left( a_{0} \cexp{0}\, \cdots\, \cexp{k-j-1} \nabla a_{k-j}\, \cdots \right)_{n} d\sigma_{\Delta^{k}}.
	\end{align*}
	Indeed, the factors preceding and following $a_{0}$ have
	total degrees $j+1$ and $k-j-1$ modulo $2$, respectively,
	and $(j+1)(k-j-1) \equiv (j+1)(k-1) \pmod{2}$. The same argument for the first term in~\eqref{eq:int_ch} gives the identity formally corresponding to $j=-1$:
	\begin{equation*}
		\fint \left\langle a_{0}, \nabla a_{1}, \ldots, \nabla a_{k} \right\rangle_{n} = \int_{\Delta^{k}} s_{k} \fint \left( a_{0} \cexp{0} \nabla a_{1} \cexp{1}\, \cdots\, \nabla a_{k} \cexp{k} \right)_{n} d\sigma_{\Delta^{k}}.
	\end{equation*}

	\noindent Substituting these identities into~\eqref{eq:int_ch} gives~\eqref{eq:Ch_ch_relation}:
	\begin{align*}
		\fint \ch_{n}^{k}(a_{0} \otimes \cdots \otimes a_{k}) &= \int_{\Delta^{k}} \underbrace{ \left( \sum_{j=-1}^{k-1} s_{k-j-1} \right) }_{=1} \fint \left( a_{0} \cexp{0}\, \cdots\, \nabla a_{k} \cexp{k} \right)_{n} d\sigma_{\Delta^{k}} \\
		&= \int_{\Delta^{k}} \fint \left( a_{0} \cexp{0}\, \cdots\, \nabla a_{k} \cexp{k} \right)_{n} d\sigma_{\Delta^{k}} = \Ch^{k} (\mathcal{C}^{n})(a_{0}, \ldots, a_{k}).
	\end{align*}
\end{proof}

We return to the proof of Theorem~\ref{th:Gorokhovsky}. By Lemma~\ref{lemma:ch_Ch_relation} and Theorem~\ref{th:character_bB_identity}, the $k$-th component of the left-hand side is
\begin{align*}
	\left[ (b^{*} + B^{*})\Ch(\mathcal{C}^{n}) \right]^{k} &= b^{*} \Ch^{k-1}(\mathcal{C}^{n}) + B^{*} \Ch^{k+1}(\mathcal{C}^{n}) = \fint (\ch_{n}^{k-1}(\Omega) \circ b + \ch_{n}^{k+1}(\Omega) \circ B ) \\
	&= \fint \left( \nabla \ch_{n-1}^{k}(\Omega) -\ K_{n}^{k} \right) = \fint (\nabla \ch_{n-1}^{k}(\Omega)) \\
	&= \fint' r_{\partial} \circ \ch_{n-1}^{k}(\Omega) = \fint' \ch_{n-1}^{k}(\partial\Omega) = \Ch^{k} (\partial\mathcal{C}^{n}).
\end{align*}
Here $\fint K_{n}^{k} = 0$ since $K_{n}^{k}$ is a sum of commutators and $\fint$ is a graded trace.

\subsection{A transgression formula for the character of a generalized chain} \label{subsec:transgression_gc}
We now study how the character of a generalized chain changes
as the connection varies. Let $\mathcal{C}_{0}^{n}$ be a generalized chain of dimension $n$ and $\eta \in \Omega^{1}$ be an arbitrary element. Consider the generalized chain
\[
	\mathcal{C}_{1}^{n} = \left(
		\Omega, \nabla_{\eta}, \theta_{\eta},
		\partial\Omega, \nabla_{r_{\partial}(\eta)}', \theta_{r_{\partial}(\eta)}',
		r_{\partial}, \rho, \fint
	\right)
\]
obtained from $\mathcal{C}_{0}^{n}$ by changing the connections and corresponding curvatures while retaining all the other data. Consider also the tuple $\widehat{\mathcal{C}}^{n+1}$ consisting of the following objects
\begin{enumerate}[label=\arabic*)]
	\item the curved algebras $(\widehat{\Omega}, \widehat{\nabla}_{\eta}, \widehat{\theta}_{\eta})$ and $(\widehat{\partial\Omega}, \widehat{\nabla}'_{r_{\partial}(\eta)}, \widehat{\theta}'_{r_{\partial}(\eta)})$ together with an epimorphism
	\[
		\widehat{r}_{\partial} = \operatorname{id}_{\dra} \otimes\ r_{\partial}:
		(
			\widehat{\Omega},
			\widehat{\nabla}_{\eta},
			\widehat{\theta}_{\eta}
		)
		\ {\relbar\joinrel\twoheadrightarrow}\
		(
			\widehat{\partial\Omega},
			\widehat{\nabla}'_{r_{\partial}(\eta)},
			\widehat{\theta}'_{r_{\partial}(\eta)}
		);
	\]
	
	\item a homomorphism of algebras $\widehat{\rho}: \mathcal{A} \rightarrow \widehat{\Omega}^{0}$;
	
	\item a functional $\displaystyle{ \widehat{\fint} }: \widehat{\Omega}^{n+1} \rightarrow \mathbb{C}$ defined by
	\[
		\widehat{\fint} \left( \alpha_{0}(t) \otimes \omega_{0} + \alpha_{1}(t)dt \otimes \omega_{1} \right) = \int_{0}^{1} \alpha_{1}(t) dt \cdot \fint \omega_{1} 
	\]
	and extended by linearity.
\end{enumerate}

\begin{lemma} \label{lemma:tensored_gc_trace}
	The functional defined above has the following properties:
	\begin{enumerate}[label=\arabic*)]
		\item for any homogeneous elements $\widehat{\omega}_{1}, \widehat{\omega}_{2} \in \widehat{\Omega}$ such that $\deg\widehat{\omega}_{1} + \deg\widehat{\omega}_{2} = n+1$, we have
		\begin{equation} \label{eq:tensored_gc_trace}
			\widehat{\fint} [\widehat{\omega}_{1}, \widehat{\omega}_{2}] = 0.
		\end{equation}
		
		\item for every $\widehat{\omega} \in \widehat{\Omega}^{n}$ such that $\widehat{r}_{\partial} (\widehat{\omega}) = 0$, we have
		\begin{equation} \label{eq:tensored_gc_hor_closedness}
			\widehat{\fint} (\nabla_{t\eta}\ \widehat{\omega}) = 0.
		\end{equation}
	\end{enumerate}
\end{lemma}

\begin{proof}
	By linearity, it suffices to verify both properties on homogeneous simple tensors.
	
	For~\eqref{eq:tensored_gc_trace}, the only nontrivial case is when exactly one of the two tensors contains $dt$. For any two elements $\alpha(t)\, \otimes\, \xi_{1}, \beta(t) dt\, \otimes\, \xi_{2} \in \widehat{\Omega}$ such that $\deg \xi_{1} + \deg\xi_{2} = n$, we have
	\begin{align*}
		\widehat{\fint} \left[ \alpha(t) \otimes \xi_{1}, \beta(t) dt \otimes \xi_{2} \right] &= (-1)^{\deg\xi_{1}} \widehat{\fint} \left( \alpha(t) \beta(t) dt \otimes [\xi_{1}, \xi_{2}] \right) \\
		&= (-1)^{\deg\xi_{1}} \int_{0}^{1} \alpha(t) \beta(t) dt \cdot \fint [\xi_{1}, \xi_{2}] = 0,
	\end{align*}
	where we have used the trace property of $\fint$.
	
	To prove~\eqref{eq:tensored_gc_hor_closedness}, observe that $\ker \widehat{r}_{\partial} = \dra[0;1] \otimes \ker r_{\partial}$. Thus, for every element $\widehat{\omega} = \alpha(t) dt \otimes \omega \in \widehat{\Omega} \cap \ker \widehat{r}_{\partial}$ we have
	\begin{equation*}
		\widehat{\fint} \nabla_{t\eta} (\alpha(t) dt \otimes \omega) = - \int_{0}^{1} \alpha(t) dt \cdot \fint (\nabla \omega) - \int_{0}^{1} t\alpha(t) dt \cdot \fint [\eta, \omega] = 0.
	\end{equation*}
	On the elements of the form $\alpha(t) \otimes \omega \in \widehat{\Omega}^{n+1}$, the identity~\eqref{eq:tensored_gc_hor_closedness} follows from the definition of the functional.
\end{proof}

Similarly, we associate to the generalized cycle $\partial\mathcal{C}_{0}^{n}$ a generalized chain $\widehat{\partial\mathcal{C}}^{n+1}$ of dimension $n$ with boundary $\partial\mathcal{C}^{n}_{1} \oplus (-\partial\mathcal{C}^{n}_{0})$ (see~\cite{Gorokhovsky}). Denote its graded trace by $\widehat{\fint}'$. The computation in the proof of Lemma~\ref{lemma:tensored_gc_trace} also shows that
\begin{equation} \label{eq:tensored_stoks}
	\widehat{\fint} (\nabla_{t\eta}\ \widehat{\omega}) = -\, \widehat{\fint}' \widehat{r}_{\partial} (\widehat{\omega})\qquad \forall \widehat{\omega} \in \widehat{\Omega}^{n}.
\end{equation}

To $\widehat{\mathcal{C}}^{n+1}$ we associate the sequence of cochains
\begin{equation*}
	\Phi(\widehat{\mathcal{C}}^{n+1}) = \left\{ \Phi^{k}(\widehat{\mathcal{C}}^{n+1}) = \widehat{\fint} \circ \ch_{n+1}^{k}(\widehat{\Omega}) \right\}_{k \geq 0} \in \CC[\text{ev/odd}].
\end{equation*}

\begin{corollary} \label{corol:gc_char_variation_identity}
	The cochains defined above satisfy
	\begin{equation} \label{eq:gc_char_variation_identity}
		(b^{*} + B^{*})\, \Phi ( \widehat{\mathcal{C}}^{n + 1} ) = -\Ch ( \widehat{\partial\mathcal{C}}^{n + 1} ) + \Ch(\mathcal{C}^{n}_{1}) - \Ch(\mathcal{C}^{n}_{0}).
	\end{equation}
\end{corollary}

\begin{proof}
	By Corollary~\ref{corol:var_ch_bB_identity}, Lemma~\ref{lemma:tensored_gc_trace}, and~\eqref{eq:tensored_stoks}, we have
	\begin{align}
		\left[ (b^{*} + B^{*})\, \Phi(\widehat{\mathcal{C}}^{n+1}) \right]^{k} &= \widehat{\fint} \left( \nabla_{t\eta} \ch_{n}^{k} (\widehat{\Omega}) + d_{t} \ch_{n}^{k} (\Omega_{t}) - K_{n+1}^{k}(\widehat{\Omega}) \right) \nonumber \\
		&= -\, \widehat{\fint}' \widehat{r}_{\partial} \ch_{n}^{k} (\widehat{\Omega})\, +\, \widehat{\fint} d_{t} \ch_{n}^{k} (\Omega_{t}) \nonumber \\
		&= -\Ch^{k} (\widehat{\partial\mathcal{C}}^{n + 1})\, +\, \widehat{\fint} d_{t} \ch_{n}^{k} (\Omega_{t}). \label{eq:gc_char_variation_preparation}
	\end{align}
	Here we have used~\eqref{eq:tensored_gc_trace} of Lemma~\ref{lemma:tensored_gc_trace} and the fact that $K_{n+1}^{k}(\widehat{\Omega})$ is a finite sum of commutators. Writing $\ch_{n}^{k}(\Omega_{t}) = \sum_{j} \gamma_{j}(t) \otimes \xi_{j}$ as a finite sum of simple tensors, we obtain
	\begin{align*}
		\widehat{\fint} d_{t} \ch_{n}^{k}(\Omega_{t}) &= \sum_{j} \widehat{\fint} \left( d \gamma_{j} \otimes \xi_{j} \right) = \sum_{j} \int_{0}^{1} d\gamma_{j}\, \fint \xi_{j} = \sum_{j} (\gamma_{j}(1) - \gamma_{j}(0)) \fint \xi_{j} \nonumber \\
		&= \fint \left( \ch_{n}^{k} (\Omega_{1}) - \ch_{n}^{k} (\Omega_{0}) \right) = \Ch^{k} (\mathcal{C}_{1}^{n}) - \Ch^{k} (\mathcal{C}_{0}^{n}).
	\end{align*}

	\noindent Substitution of the last equality into~\eqref{eq:gc_char_variation_preparation} completes the proof.
\end{proof}

\section{Applications to generalized chains with coboundary}
\label{sec:chain with coboundary}
We now introduce a modification of the notion of a generalized chain in which the graded trace is replaced by a linear functional, which is not a trace.

\begin{definition} \label{def:gen_chain_with_coboundary}
A \textit{generalized chain with coboundary} $\mathcal{C}^{n}$ of dimension $n$ over an algebra $\mathcal{A}$ is a tuple consisting of the following objects:
	\begin{enumerate}[label=\arabic*)]
		\item curved algebras $(\Omega, \nabla, \theta)$ and $(\delta\Omega, \nabla', \theta')$;

		\item homomorphisms of algebras $\rho: \mathcal{A} \rightarrow \Omega^{0}$ and $r_{\delta}: \Omega^{\bullet} \rightarrow \delta\Omega^{\bullet}$ such that $\theta' = r_{\delta} (\theta)$;

		\item a closed linear functional $\fint: \Omega^{n} \rightarrow \mathbb{C}$ and a closed graded trace $\fint': \delta\Omega^{n + 1} \rightarrow \mathbb{C}$ such that
			\begin{equation} \label{eq:integrals_relation}
				\fint [ a, \omega ] = \fint' \nabla' r_{\delta} (a) \cdot r_{\delta} (\omega), \qquad\text{for all $a \in \Omega^{0}$ and $\omega \in \Omega^{n}$},
			\end{equation}
and, for every $\omega' \in \delta\Omega^{n+1} \cap (I^{2} + r_{\delta} (\Omega))$, where $I \subset \delta\Omega$ is the two-sided ideal generated by the subspace $(\nabla'r_{\delta} - r_{\delta}\nabla)\Omega$, we have
			\begin{equation} \label{eq:integral_ideal_condition}
				\fint' \omega' = 0.
			\end{equation}
	\end{enumerate}
\end{definition}

\begin{remark}
	The homomorphism $r_{\delta}$ need not commute with the
	connections and hence need not be a morphism of curved
	algebras. An explicit example is given in
	Subsection~\ref{sec:BdM_gen_chain_with_coboundary}.
\end{remark}

It follows from the above definition that the tuple
\[
	\delta\mathcal{C}^{n} = \left(
		\delta\Omega, \nabla', \theta',
		\rho' = r_{\delta} \circ \rho,
		\fint'
	\right)
\]
is a generalized cycle of dimension $n + 1$ over $\mathcal{A}$ in the sense of Definition~\ref{def:generalized_chain}. We call this cycle the \textit{coboundary} of the chain $\mathcal{C}^{n}$.

\begin{definition}
The \textit{character} of a generalized chain with coboundary $\mathcal{C}^{n}$ is the sequence of cochains $\Ch(\mathcal{C}^{n}) \in \CC[\text{ev/odd}]$ whose components $\Ch^{k} (\mathcal{C}^{n}) \in \CC[k]$ are given by
\begin{equation} \label{expr:boundary_character}
	\Ch^{k}(\mathcal{C}^{n}) (a_{0}, \ldots, a_{k}) = \fint \ch_{n}^{k}(a_{0} \otimes \cdots \otimes a_{k}).
\end{equation}
\end{definition}

\begin{lemma} \label{lemma:cocycle_identity}
	The character~\eqref{expr:boundary_character} of a generalized chain with coboundary $\mathcal{C}^{n}$ satisfies
	\begin{equation} \label{eq:coboundary_identity}
		(b^{*} + B^{*})\Ch(\mathcal{C}^{n}) = -\Ch(\delta\mathcal{C}^{n}).
	\end{equation}
\end{lemma}

\begin{proof}
	By Theorem~\ref{th:character_bB_identity} and the closedness of $\fint$, we have
	\begin{align*}
		b^{*} \Ch^{k-1}(\mathcal{C}^{n}) + B^{*} \Ch^{k+1}(\mathcal{C}^{n}) &= \fint (\ch_{n}^{k-1} \circ\ b + \ch_{n}^{k+1} \circ\ B ) = \fint \left( \nabla \ch_{n-1}^{k} -\ K_{n}^{k} \right) \\
		&= -\sum_{j=0}^{k-1} (-1)^{(j+1)(k-1)} \fint \left[ a_{k-j}, \left\langle \nabla a_{k-j+1}, \ldots, a_{0}, \ldots \right\rangle_{n} \right].
	\end{align*}
	We apply~\eqref{eq:integrals_relation} and use the trace property of $\fint'$ to cyclically permute the factors so that each integrand starts with $r_{\delta}(a_{0})$. Relabeling the simplex coordinates, we obtain
	\begin{align*}
		\left[ (b^{*} + B^{*})\Ch(\mathcal{C}^{n}) \right]^{k} = -\sum_{j=0}^{k-1} (-1)^{(j+1)(k-1)} \fint' \nabla' r_{\delta} (a_{k-j}) \cdot r_{\delta} \left\langle \nabla a_{k-j+1}, \ldots, a_{0}, \ldots \right\rangle_{n} \\
		= -\sum_{j=0}^{k-1} \int_{\Delta^{k}} \fint' \left( r_{\delta} (a_{0}) e^{-s_{0} \theta'} \cdots \nabla' r_{\delta} (a_{k-j}) e^{-s_{k-j} \theta'} \cdots r_{\delta} (\nabla a_{k}) e^{-s_{k} \theta'} \right)_{n+1} d\sigma_{\Delta^{k}}.
	\end{align*}
We claim that the preceding expression is equal to
	\begin{align*}
		\left[ (b^{*} + B^{*})\Ch(\mathcal{C}^{n}) \right]^{k} &= - \int_{\Delta^{k}} \fint' \left( r_{\delta} (a_{0}) e^{-s_{0}\theta'} \nabla' r_{\delta} (a_{1}) \cdots \nabla' r_{\delta} (a_{k}) e^{-s_{k} \theta'} \right)_{n+1} d\sigma_{\Delta^{k}} \\
		&= -\Ch^{k}(\delta\mathcal{C}^{n}).
	\end{align*}
Indeed, substituting $\nabla'r_{\delta} = (\nabla'r_{\delta} - r_{\delta} \nabla) + r_{\delta} \nabla$ into the integrand and expanding the product, we divide the resulting terms into three groups according to whether they contain no factors of the form $(\nabla'r_{\delta} - r_{\delta} \nabla)a$, exactly one such factor, or at least two such factors. The terms of the first kind belong to $r_{\delta} (\Omega)$ and those of the third kind to $I^2$. By~\eqref{eq:integral_ideal_condition}, the functional $\fint'$ annihilates both. For the same reason, in the terms of the second kind we may replace $(\nabla'r_{\delta} - r_{\delta} \nabla)a$ by $\nabla'r_{\delta}(a)$, recovering the preceding expression.
\end{proof}

\subsection{A transgression formula for the character of a generalized chain with coboundary} \label{subsec:transgression_gcwc}

Let $\mathcal{C}_{0}^{n}$ be a generalized chain of dimension $n$ with coboundary, and $\eta \in \Omega^{1}$ be an arbitrary element satisfying
\begin{equation} \label{eq:gcwc_transgression_conditions}
	\nabla' r_{\delta} (\eta) = r_{\delta} (\nabla\eta)\qquad\text{and}\qquad \fint [\eta, \omega] = 0\quad \forall \omega \in \Omega^{n-1}.
\end{equation}

\noindent Under these assumptions, the tuple
\[
	\mathcal{C}_{1}^{n} = \left(
		\Omega, \nabla_{\eta}, \theta_{\eta},
		\delta\Omega, \nabla_{r_{\delta}(\eta)}', \theta_{r_{\delta}(\eta)}',
		r_{\delta}, \rho, \fint
	\right)
\]
defines a generalized chain of dimension $n$ with coboundary. As in Subsection~\ref{subsec:transgression_gc}, we define the tuples $\widehat{\mathcal{C}}^{n+1}$ and $\widehat{\delta\mathcal{C}}^{n+1}$. A direct verification shows that $\widehat{\delta\mathcal{C}}^{n+1}$ defines a generalized chain of dimension $n+2$ with boundary $\delta\mathcal{C}_{1}^{n} \oplus (-\delta\mathcal{C}_{0}^{n})$.
\begin{lemma} \label{lemma:tensored_gcwc_props}
	The tuple $\widehat{\mathcal{C}}^{n+1}$ defined above has the following properties:
	\begin{enumerate}[label=\arabic*)]
		\item for any element $\widehat{\omega} \in \widehat{\Omega}^{n}$ we have
		\begin{equation} \label{eq:tensored_closedness}
			\widehat{\fint}\, (\nabla_{t\eta} \widehat{\omega}) = 0.
		\end{equation}
		
		\item for any elements $\widehat{a} \in \widehat{\Omega}^{0}$ and $\widehat{\omega} \in \widehat{\Omega}^{n+1}$ we have
		\begin{equation} \label{eq:tensored_fedosov_stoks}
			\widehat{\fint} [\widehat{a}, \widehat{\omega}] = -\, \widehat{\fint}' \widehat{\nabla}' \widehat{r}_{\delta} (\widehat{a}) \cdot \widehat{r}_{\delta} (\widehat{\omega}).
		\end{equation}
		
		\item the following identity of graded operators holds
		\begin{equation} \label{eq:graded_operators}
			\widehat{\nabla}' \widehat{r}_{\delta} - \widehat{r}_{\delta} \widehat{\nabla} = \operatorname{id} \otimes (\nabla' r_{\delta} - r_{\delta} \nabla).
		\end{equation}
		
		\item for any element $\widehat{\omega}' \in \widehat{\delta\Omega}^{n+2} \cap (\widehat{I}^{2} + \widehat{r}_{\delta} (\widehat{\Omega}))$, where $\widehat{I}$ is the two-sided ideal generated by the subspace $(\widehat{\nabla}' \widehat{r}_{\delta} - \widehat{r}_{\delta} \widehat{\nabla}) \widehat{\Omega}$, we have
		\begin{equation} \label{eq:tensored_ideal_condition}
			\widehat{\fint}' \widehat{\omega}' = 0.
		\end{equation}
	\end{enumerate}
\end{lemma}

\begin{proof}
	To prove~\eqref{eq:tensored_closedness}, it suffices by the definition of $\widehat{\fint}$ to consider elements of the form $\widetilde{\omega} = \alpha(t) dt \otimes \omega$, where $\alpha \in C^{\infty} ([0;1])$ and $\omega \in \Omega^{n-1}$. We have
	\[
		\widehat{\fint}\, (\nabla_{t\eta} \widetilde{\omega}) = - \int_{0}^{1} \alpha(t) dt\, \cdot \fint\, (\nabla \omega) - \int_{0}^{1} t\alpha(t) dt\, \cdot \fint\, [\eta, \omega] = 0,
	\]
	where we have used the closedness of $\fint$ and the choice of $\eta$.

	Since both sides of~\eqref{eq:tensored_fedosov_stoks} are bilinear, it suffices to consider elements of the form $\widehat{a} = \alpha_{0}(t) \otimes a$ and $\widehat{\omega} = \alpha_{1}(t) \otimes \omega_{0} + \beta(t) dt \otimes \omega_{1}$. For these elements, the left-hand side of~\eqref{eq:tensored_fedosov_stoks} is
	\begin{align*}
		\widehat{\fint} [\widehat{a}, \widehat{\omega}] &= \widehat{\fint} \alpha_{0}(t) \beta(t) dt \otimes [a, \omega_{1}] = \int_{0}^{1} \alpha_{0}(t)\beta(t) dt \cdot \fint [a, \omega_{1}] \\
		&= \int_{0}^{1} \alpha_{0}(t)\beta(t) dt \cdot \fint' \nabla' r_{\delta}(a) \cdot r_{\delta}(\omega_{1}).
	\end{align*}
	To compute the right-hand side, observe that
	\begin{align*}
		\widehat{\nabla}' \widehat{r}_{\delta} (\widehat{a}) &= d_{t} \alpha_{0} \otimes r_{\delta}(a) + \alpha_{0} \otimes \nabla' r_{\delta}(a) + t\alpha_{0} \otimes [r_{\delta} (\eta), r_{\delta} (a)] \\
		\widehat{r}_{\delta} (\widehat{\omega}) &= \alpha_{1} \otimes r_{\delta} (\omega_{0}) + \beta dt \otimes r_{\delta} (\omega_{1}).
	\end{align*}
	Hence the right-hand side of~\eqref{eq:tensored_fedosov_stoks} is equal to
	\[\begin{aligned}
		\int_{0}^{1} \alpha_{0}(t)\ \beta(t)\ dt \cdot \fint' \nabla' r_{\delta} (a) \cdot r_{\delta} (\omega_{1}) + \int_{0}^{1}t\alpha_{0}(t)\ \beta(t)\ dt \cdot \fint' r_{\delta} ([\eta, a] \cdot \omega_{1}) \\
		- \int_{0}^{1} \alpha_{1} d_{t} \alpha_{0} \cdot \fint' r_{\delta} (a \omega_{0}) = \int_{0}^{1} \alpha_{0}(t) \beta(t) dt \cdot \fint' \nabla' r_{\delta} (a) \cdot r_{\delta} (\omega_{1}).
	\end{aligned}\]
	Here we have used the fact that $\fint'$ vanishes on $r_{\delta}(\Omega^{n+1})$ by~\eqref{eq:integral_ideal_condition}.
	
	To prove~\eqref{eq:graded_operators}, let $\alpha \otimes \xi \in \widehat{\Omega}$ be a homogeneous element. Then
	\begin{align*}
		(\widehat{\nabla}' \widehat{r}_{\delta} - \widehat{r}_{\delta} \widehat{\nabla}) (\alpha \otimes \xi) = &\widehat{\nabla}' (\alpha \otimes r_{\delta}(\xi)) - \widehat{r}_{\delta} \left( d_{t} \alpha \otimes \xi + (-1)^{\deg\alpha} \alpha \otimes \nabla\xi + (-1)^{\deg\alpha} t\alpha \otimes [\eta, \xi] \right) \\
		= &d_{t} \alpha \otimes r_{\delta}(\xi) + (-1)^{\deg\alpha} \alpha \otimes \nabla' r_{\delta}(\xi) + (-1)^{\deg\alpha} t\alpha \otimes [r_{\delta}(\eta), r_{\delta} (\xi)] \\
		- &d_{t} \alpha \otimes r_{\delta}(\xi) - (-1)^{\deg\alpha} \alpha \otimes r_{\delta}(\nabla\xi) - (-1)^{\deg\alpha} t\alpha \otimes r_{\delta}([\eta, \xi]) \\
		= &(-1)^{\deg\alpha} \alpha \otimes (\nabla' r_{\delta} - r_{\delta} \nabla) \xi.
	\end{align*}
	
	It follows from~\eqref{eq:graded_operators} that $\widehat{I}^{2} = \dra \otimes I^{2}$. We also have the equality $\widehat{r}_{\delta} (\widehat{\Omega}) = \dra \otimes r_{\delta}(\Omega)$. The identity~\eqref{eq:tensored_ideal_condition} now follows directly from the definition of $\widehat{\fint}'$ and condition~\eqref{eq:integral_ideal_condition}.
\end{proof}

To $\widehat{\mathcal{C}}^{n+1}$ we associate the sequence of cochains
\begin{equation*}
	\Phi(\widehat{\mathcal{C}}^{n+1}) = \left\{ \Phi^{k}(\widehat{\mathcal{C}}^{n+1}) = \widehat{\fint} \circ \ch_{n+1}^{k}(\widehat{\Omega}) \right\}_{k \geq 0} \in \CC[\text{ev/odd}].
\end{equation*}

\begin{corollary} \label{corol:gcwc_char_variation_identity}
	The cochains defined above satisfy
	\begin{equation} \label{eq:gcwc_char_variation_identity}
		(b^{*} + B^{*})\, \Phi(\widehat{\mathcal{C}}^{n+1}) = \Ch(\widehat{\delta\mathcal{C}}^{n+1}) + \Ch(\mathcal{C}^{n}_{1}) - \Ch(\mathcal{C}^{n}_{0}).
	\end{equation}
\end{corollary}

\begin{proof}
	By Corollary~\ref{corol:var_ch_bB_identity} and~\eqref{eq:tensored_closedness}, we have
	\begin{align}
		\left[ (b^{*} + B^{*}) \Phi(\widehat{\mathcal{C}}^{n+1}) \right]^{k} &= \widehat{\fint} \left( \nabla_{t\eta} \ch_{n}^{k} (\widehat{\Omega}) + d_{t} \ch_{n}^{k} (\Omega_{t}) - K_{n+1}^{k}(\widehat{\Omega}) \right) \nonumber \\
		&= \widehat{\fint} \left( d_{t} \ch_{n}^{k} (\Omega_{t}) - K_{n+1}^{k}(\widehat{\Omega}) \right). \label{eq:gcwc_char_variation_preparation}
	\end{align}
	As in the proof of
	Corollary~\ref{corol:gc_char_variation_identity}, we obtain
	\begin{equation*}
		\widehat{\fint} d_{t} \ch_{n}^{k} (\Omega_{t}) = \Ch^{k} (\mathcal{C}_{1}^{n}) - \Ch^{k} (\mathcal{C}_{0}^{n}).
	\end{equation*}
	
	\noindent The argument at the end of the proof of Lemma~\ref{lemma:cocycle_identity}, together with~\eqref{eq:tensored_fedosov_stoks} and~\eqref{eq:tensored_ideal_condition}, yields
	\[
		\widehat{\fint} K_{n+1}^{k}(\widehat{\Omega}) = - \Ch^{k} (\widehat{\delta\mathcal{C}}^{n+1}).
	\]
	Substituting the last two identities into~\eqref{eq:gcwc_char_variation_preparation} gives~\eqref{eq:gcwc_char_variation_identity}.
\end{proof}

\section{Cyclic cocycles on the symbol algebra}
\subsection{The Boutet de Monvel symbol algebra}
We briefly recall the definition of the symbol algebra of Boutet de Monvel operators.

Let $M$ be a smooth compact Riemannian manifold of dimension $\dim M = n \geq 2$ with boundary $\partial M$. We use local coordinates $x = (x_{1}, \ldots, x_{n})$ on $M$, chosen near the boundary so that $x_{n}$ is a \textit{boundary defining function} and the manifold is given by $x_{n} \geq 0$. Thus near each boundary point we have local boundary coordinates $x' = (x_{1}, \ldots, x_{n-1})$.

Let $\pi: T^{*} M \rightarrow M$ and $\pi_{1}: T^{*} (\partial M) \rightarrow \partial M$ denote the cotangent bundle projections. We write the corresponding local coordinates as
\[
	(x, \xi) = (x_{1}, \ldots, x_{n}, \xi_{1}, \ldots, \xi_{n})
	\qquad\text{and}\qquad
	(x', \xi') = (x_{1}, \ldots, x_{n-1}, \xi_{1}, \ldots, \xi_{n-1}),
\]
respectively. As symplectic manifolds, the bundles $T^{*} M$ and $T^{*} (\partial M)$ are orientable and we orient them by the forms
\[
	d\xi_{1} \wedge dx_{1} \wedge \cdots \wedge d\xi_{n} \wedge dx_{n}
	\qquad\text{and}\qquad
	d\xi_{1} \wedge dx_{1} \wedge \cdots \wedge d\xi_{n-1} \wedge dx_{n-1},
\]
respectively. The induced orientation on $\partial (T^{*} M) \cong T^{*} (\partial M) \times \mathbb{R}$ is given by $d\xi_{1} \wedge dx_{1} \wedge \cdots \wedge d\xi_{n-1} \wedge dx_{n-1} \wedge d\xi_{n}$. We write $T^{*}_{0} M = T^{*} M \backslash 0$ and $T^{*}_{0} (\partial M) = T^{*} (\partial M) \backslash 0$ for the corresponding bundles with their zero sections removed.

Let $E$ and $F$ be complex vector bundles over $M$ and $\partial M$, respectively. A \textit{Boutet de Monvel operator} is a matrix operator of the form
\begin{equation*}
	D = \begin{pmatrix}
		A + G & C \\
		B & Q
	\end{pmatrix}: \begin{matrix}
		C^{\infty} (M, E) & & C^{\infty} (M, E) \\
		\oplus & \longrightarrow & \oplus \\
		C^{\infty} (\partial M, F) & & C^{\infty} (\partial M, F).
	\end{matrix}
\end{equation*}
Here $A$ is a pseudodifferential operator satisfying the transmission condition, $G$ is a singular Green operator, $B$ is a boundary operator, $C$ is a coboundary operator, and $Q$ is a pseudodifferential operator on $\partial M$. For precise definitions, we refer the reader to~\cite{RempelSchulze, Schrohe, Boutet, Grubb}. Here we shall only need the corresponding symbol algebra, which we describe below.

Boutet de Monvel operators of order zero and type zero form an algebra, which we denote by $\mathcal{A}_{\text{BdM}}$. Its symbol algebra
\[
	\Sigma = \mathcal{A}_{\text{BdM}} / \mathcal{K} \subset \Sigma_{\mathrm{int}} \oplus \Sigma_{\mathrm{b}}
\]
is the quotient by the two-sided ideal $\mathcal{K}$ of compact operators in $\mathcal{A}_{\text{BdM}}$. It is a subalgebra of the direct sum of the \textit{interior symbol algebra} $\Sigma_{\mathrm{int}}$ and the \textit{boundary symbol algebra} $\Sigma_{\mathrm{b}}$. Let us describe them explicitly below.

\paragraph{The interior symbol algebra.} The \emph{interior symbol algebra} $\Sigma_{\mathrm{int}}$ consists of the smooth sections
\[
	a = a(x', x_{n}, \xi', \xi_{n}) \in C^{\infty}( T^{*}_{0} M, \pi^{*} \End (E)),
\]
that are homogeneous of degree $0$ in the covariables $(\xi', \xi_{n})$ and satisfy the transmission condition. A symbol $a$ homogeneous of integer degree $m$ satisfies the {\em transmission condition} if at any boundary point $x' \in \partial M$, for any integer $k \geq 0$, any multi-index $\alpha = (\alpha_{1}, \ldots, \alpha_{n-1}) \in \mathbb{Z}_{+}^{n-1}$, and every $\xi_{n} \neq 0$, one has the equality
\begin{equation} \label{expr:transmission_condition}
	\partial^{k}_{x_{n}} \partial^{\alpha}_{\xi'} a (x', 0, 0, \xi_{n}) = (-1)^{m + |\alpha|} \partial^{k}_{x_{n}} \partial^{\alpha}_{\xi'} a (x', 0, 0, -\xi_{n}).
\end{equation}
The algebra $\Sigma_{\mathrm{int}}$ is unital, with the identity section as its unit.
\vspace{5pt}

\paragraph{The boundary symbol algebra.} We need the following auxiliary spaces and maps:
\begin{itemize}
	\item the Fr\'echet spaces $H^{\pm} = \mathcal{F}(\mathcal{S}(\overline{\mathbb{R}}_{\pm}))$ of Fourier transforms of Schwartz functions on the half-lines $\overline{\mathbb{R}}_{\pm}$;
	\item the natural projections $\Pi^{\pm}: H \rightarrow H^{\pm}$ where $H = H^{+} \oplus H^{-}$;
	\item the functional $\Pi': H \rightarrow \mathbb{C}$ given by $\Pi'u = \displaystyle{ \lim_{x_{n} \to 0^{+}}} \left(\mathcal{F}^{-1}_{\xi_{n} \to x_{n}} u \right)(x_{n})$, which for $u \in H \cap L^{1}(\mathbb{R})$ has the integral representation
	\begin{equation} \label{eq:pi_integral_repr}
		\Pi' u = \frac{1}{2\pi} \int_{\mathbb{R}} u(\xi_{n}) d\xi_{n};
	\end{equation}
	\item the bundle $\mathcal{L}_{E, F} = \pi_{1}^{*} \mathcal{L}\left( (E|_{\partial M} \otimes H^{+}) \oplus F \right)$ over $T^{*} (\partial M)$ whose fiber at $(x', \xi')$ is the space of continuous linear operators on $(E_{x'} \otimes H^{+}) \oplus F_{x'}$.
\end{itemize}

A boundary symbol is constructed from the following smooth sections:
\begin{itemize}
	\item $a \in C^{\infty}(T^{*}_{0} M|_{\partial M}, \pi_{1}^{*} \End(E)|_{\partial (T^{*}_{0} M)})$, the restriction to the boundary of an interior symbol satisfying the transmission condition~\eqref{expr:transmission_condition};
	\item $g \in C^{\infty}(T^{*}_{0} (\partial M), \pi_{1}^{*} \End(E|_{\partial M}) \otimes (H_{\xi_{n}}^{+} \widehat{\otimes} H_{\eta_{n}}^{-}))$, where $\widehat{\otimes}$ denotes the topological tensor product of Fr\'echet spaces (see, for example,~\cite{RempelSchulze});
	\item $c \in C^{\infty}(T^{*}_{0} (\partial M), \pi_{1}^{*} \Hom(F, E|_{\partial M}) \otimes H^{+})$;
	\item $b \in C^{\infty}(T^{*}_{0} (\partial M), \pi_{1}^{*} \Hom(E|_{\partial M}, F) \otimes H^{-})$;
	\item $q \in C^{\infty}(T^{*}_{0} (\partial M), \pi_{1}^{*} \End F)$.
\end{itemize}

At each point $(x', \xi') \in T^{*}_{0} (\partial M)$ these sections define an operator
\begin{equation} \label{expr:local_boundary_symbol_repr}
	a_{\mathrm{b}} (x', \xi') = \begin{pmatrix}
		\Pi^{+} a + \Pi_{\eta_{n}}' g & c \\
		\Pi' b & q
	\end{pmatrix}: \begin{matrix}
		E_{x'} \otimes H^{+} & & E_{x'} \otimes H^{+} \\
		\oplus & \rightarrow & \oplus \\
		F_{x'} & & F_{x'}
	\end{matrix}	
\end{equation}
\begin{equation*}
	a_{\mathrm{b}} (x', \xi') \begin{pmatrix} u(\xi_{n}) \\ v \end{pmatrix} = \begin{pmatrix}
		\Pi^{+}(a(\xi_{n}) u(\xi_{n})) + \Pi_{\eta_{n}}' (g(\xi_{n}, \eta_{n})u(\eta_{n})) + c(\xi_{n})v \\
		\Pi'(b(\xi_{n})u(\xi_{n})) + qv
	\end{pmatrix},
\end{equation*}
smoothly depending on the point $(x', \xi')$. Globally, this family of operators defines a smooth section
\begin{equation} \label{global_boundary_symb_repr}
	a_{\mathrm{b}} \in C^{\infty}(T^{*}_{0} (\partial M), \mathcal{L}_{E, F}),
\end{equation}
called a \textit{boundary symbol}. The function $a$ in~\eqref{expr:local_boundary_symbol_repr} is called the \textit{operator symbol} of the boundary symbol $a_{\mathrm{b}}$ and is denoted by $\sigma(a_{\mathrm{b}}) = a$.

For operator-valued boundary symbols, we use the following
notion of twisted homogeneity. To state it, introduce the dilation operator
\[
	\varkappa_{\lambda}: (E_{x'} \otimes H^{+}) \oplus F_{x'} \rightarrow (E_{x'} \otimes H^{+}) \oplus F_{x'},\quad \varkappa_{\lambda} (u(\xi_{n}), v) = (\lambda^{1/2} u(\lambda \xi_{n}), v).
\]
A boundary symbol $a_{\mathrm{b}}$ is \textit{twisted homogeneous} of order $m$ if, for every point $(x', \xi') \in T^{*}_{0} (\partial M)$ and every $\lambda > 0$,
\begin{equation} \label{eq:twisted_homogeneous_cond}
	a_{\mathrm{b}}(x', \lambda \xi') = \lambda^{m} \left( \varkappa_{\lambda}^{-1} \circ a_{\mathrm{b}}(x', \xi') \circ \varkappa_{\lambda} \right).
\end{equation}

The twisted homogeneity condition~\eqref{eq:twisted_homogeneous_cond} is equivalent to joint homogeneity of the functions $a,g,b,c,q$ in~\eqref{expr:local_boundary_symbol_repr} with respect to the covariables. For a boundary symbol of order $m$, the functions $a$ and $q$ are homogeneous of degree $m$, $g$ is of degree $m-1$ and $b$ and $c$ are of degree $m-1/2$. Although differentiation with respect to the covariables $\xi'$ lowers the degree of homogeneity, the exterior differential of a symbol is a differential form of the same degree of twisted homogeneity.

Let $\Sigma_{\mathrm{b}} \subset C^{\infty}(T^{*}_{0} (\partial M), \mathcal{L}_{E, F})$ denote the vector space of all boundary symbols~\eqref{global_boundary_symb_repr} that are twisted homogeneous of order $0$. As shown in~\cite{RempelSchulze}, $\Sigma_{\mathrm{b}}$ is an algebra under operator composition. We call it the \emph{boundary symbol algebra}. The map assigning to each boundary symbol its operator symbol,
\begin{equation} \label{def:op_symb_map}
	\sigma: \Sigma_{\mathrm{b}} \rightarrow C^{\infty}(T^{*}_{0} M|_{\partial M}, \pi^{*} \End(E)|_{\partial (T^{*}_{0} M)}),
\end{equation}
is an algebra homomorphism.

The algebra $\Sigma_{\mathrm{b}}$ is unital. In terms of the entries in~\eqref{expr:local_boundary_symbol_repr}, the unit is given by $a = 1$, $q = 1$, $g = 0$, $c = 0$, and $b = 0$.

\paragraph{The symbol algebra of Boutet de Monvel operators.} The symbol algebra $\Sigma$ consists of the pairs $(a_{\mathrm{int}}, a_{\mathrm{b}})$ satisfying the compatibility condition
\[
	\Sigma = \left\{ (a_{\mathrm{int}}, a_{\mathrm{b}}) \in \Sigma_{\mathrm{int}} \oplus \Sigma_{\mathrm{b}}\ \big|\ a_{\mathrm{int}}|_{\partial (T^{*}_{0} M)} = \sigma(a_{\mathrm{b}}) \right\}.
\]

Since $\Sigma_{\mathrm{int}}$ and $\Sigma_{\mathrm{b}}$ are unital, so is $\Sigma$.

In the next two subsections we construct a generalized chain over the interior symbol algebra and a generalized chain with coboundary over the boundary symbol algebra.

\subsection{A generalized chain over the interior symbol algebra}
Following~\cite{Gorokhovsky}, we consider the graded algebra
\begin{equation*}
	\Omega_{\mathrm{int}} = \mathop{\text{\Large$\oplus$}}\limits_{k=0}^{2n} \Omega_{\mathrm{int}}^{k} \subset \Omega(T^{*}_{0} M, \pi^{*} \End(E))
\end{equation*}
of differential forms on $T^{*}_{0} M$ with values in $\pi^{*} \End (E)$ that are homogeneous of degree $0$. There is a natural inclusion $\rho_{\mathrm{int}}: \Sigma_{\mathrm{int}} \hookrightarrow \Omega_{\mathrm{int}}^{0}$.

Let us choose a connection $\nabla_{E}: C^{\infty} (M, E) \rightarrow \Omega^{1} (M, E)$ on $E$ with curvature $\theta_{E} \in \Omega^{2}(M, \End(E))$. Let $\widetilde{\nabla}_{E}$ denote the connection on $\pi^{*}\End E$ obtained by pulling back the induced connection on $\End E$:
\begin{equation} \label{expr:interior_connection_formula}
	\widetilde{\nabla}_{E}: \Omega^{\bullet} (T^{*}M, \pi^{*}\End E) \longrightarrow \Omega^{\bullet + 1} (T^{*}M, \pi^{*}\End E).
\end{equation}

\noindent In local coordinates this connection acts on elements $\omega \in \Omega_{\mathrm{int}}$ by $\widetilde{\nabla}_{E}\, \omega = d_{x, \xi}\,\omega + [\alpha_{E}, \omega]$, where $\alpha_{E}$ is the pullback of the local connection $1$-form of $\nabla_{E}$. Hence, it preserves the homogeneity of forms and we obtain a well-defined connection and curvature
\begin{equation*}
	\nabla_{\mathrm{int}} = \widetilde{\nabla}_{E} \big|_{T^{*}_{0} M}: \Omega_{\mathrm{int}}^{\bullet}
	\rightarrow \Omega_{\mathrm{int}}^{\bullet + 1},
	\qquad \theta_{\mathrm{int}} = \pi^{*} \theta_{E} \in \Omega_{\mathrm{int}}^{2}.
\end{equation*}

The triple $(\Omega_{\mathrm{int}}, \nabla_{\mathrm{int}}, \theta_{\mathrm{int}})$ is the first curved algebra from Definition~\ref{def:generalized_chain}.

Restricting the forms in $\Omega_{\mathrm{int}}$ to the boundary $\partial(T^{*}_{0} M) \cong (T^{*}(\partial M) \times \mathbb{R}) \backslash 0$, we obtain the graded algebra
\begin{equation} \label{boundary_ga}
	\partial\Omega_{\mathrm{int}} = \mathop{\text{\Large$\oplus$}}\limits_{k=0}^{2n-1} \partial\Omega_{\mathrm{int}}^{k} \subset \Omega \left( \partial (T^{*}_{0} M), (\pi^{*} \End E)|_{\partial (T^{*}_{0} M)} \right).
\end{equation}

\noindent The restriction homomorphism $r_{\partial}: \Omega_{\mathrm{int}} \rightarrow \partial\Omega_{\mathrm{int}}$ is surjective. Let $\nabla_{\mathrm{int}}'$ denote the restriction of $\nabla_{\mathrm{int}}$ and $\theta_{\mathrm{int}}'$ its curvature. Then $\nabla_{\mathrm{int}}' r_{\partial} = r_{\partial} \nabla_{\mathrm{int}}$ and $\theta_{\mathrm{int}}' = r_{\partial}(\theta_{\mathrm{int}})$. We thus obtain the second curved algebra $(\partial\Omega_{\text{int}}, \nabla_{\text{int}}', \theta_{\text{int}}')$. Finally, we define a functional by
\begin{equation} \label{expr:interior_graded_trace}
	\fint_{\mathrm{int}}: \Omega_{\mathrm{int}}^{2n-1} \rightarrow \mathbb{C},\qquad \fint_{\mathrm{int}} \omega := \int_{S^{*}M} \tr (\omega),
\end{equation}
where $\tr$ denotes the endomorphism trace and $S^{*}M \subset T^{*}_{0} M$ is the unit cosphere bundle of covectors of length one. The identity $\tr \nabla_{\mathrm{int}} = d \tr$ and Stokes' theorem give, for every $\omega \in \Omega^{2n-2}_{\mathrm{int}}$,
\begin{equation*}
	\fint_{\mathrm{int}} \left( \nabla_{\mathrm{int}} \omega \right) = \int_{S^{*}M} \tr (\nabla_{\mathrm{int}} \omega) = \int_{S^{*}M} d \tr (\omega) = \int_{\partial (S^{*}M)} \tr (\omega).
\end{equation*}
The last integral vanishes whenever $r_{\partial}(\omega) = 0$. Hence this functional satisfies condition~3 of Definition~\ref{def:generalized_chain} and we have thus proved the following
\begin{lemma}
	The tuple $\mathcal{C}^{2n-1}_{\mathrm{int}} = \left(
		\Omega_{\mathrm{int}}, \nabla_{\mathrm{int}}, \theta_{\mathrm{int}},
		\partial\Omega_{\mathrm{int}}, \nabla_{\mathrm{int}}', \theta_{\mathrm{int}}',
		r_{\partial}, \rho_{\mathrm{int}},
		\fint_{\mathrm{int}}
	\right)$ defines a generalized chain of dimension $2n-1$ over the interior symbol algebra $\Sigma_{\mathrm{int}}$.
\end{lemma}

As discussed in Section~\ref{sec:gen_chain}, we have the following generalized cycle
\[
	\partial\mathcal{C}_{\mathrm{int}}^{2n-1} = \left( \partial\Omega_{\mathrm{int}}, \nabla_{\mathrm{int}}', \theta_{\mathrm{int}}', \rho_{\mathrm{int}}' = r_{\partial} \circ \rho_{\mathrm{int}}, \fint_{\mathrm{int}}' \right).
\]

\subsection{A generalized chain with coboundary over the boundary symbol algebra} \label{sec:BdM_gen_chain_with_coboundary}
Let $\Omega_{\mathrm{b}}^{k} \subset \Omega^{k}(T^{*}_{0}(\partial M),\mathcal{L}_{E,F})$ be the space of $\mathcal{L}_{E,F}$-valued differential $k$-forms on $T^{*}_{0}(\partial M)$ that are twisted homogeneous of degree zero. We require each form $\omega \in \Omega_{\mathrm{b}}^{k}$ to have the local expression
\[
	\omega = \sum_{|\alpha| + |\beta| = k} \omega_{\alpha \beta}(x', \xi') (dx')^{\alpha} (d\xi')^{\beta},
\]
where the coefficients $\omega_{\alpha \beta}$ are boundary symbols~\eqref{expr:local_boundary_symbol_repr} that are twisted homogeneous of order $-|\beta|$, and their operator symbols $a_{\alpha \beta} = \sigma(\omega_{\alpha \beta})$ satisfy the transmission property~\eqref{expr:transmission_condition} for symbols of order $-|\beta|$. Consider the graded algebra
\begin{equation*}
	\Omega_{\mathrm{b}} = \mathop{\text{\Large$\oplus$}}\limits_{k=0}^{2n-2} \Omega_{\mathrm{b}}^{k} \subset \Omega \left(T^{*}_{0} (\partial M), \mathcal{L}_{E, F} \right).
\end{equation*}
There is a natural isomorphism $\rho_{\mathrm{b}}: \Sigma_{\mathrm{b}} \xrightarrow{\cong} \Omega_{\mathrm{b}}^{0}$. Choose a connection $\nabla_{F}$ on $F$ and, as in the preceding subsection, define a connection on $\Omega_{\mathrm{b}}$ by
\begin{equation} \label{expr:boundary_connection_formula}
	(\widetilde{\nabla}_{E} \otimes \operatorname{id}) \oplus \widetilde{\nabla}_{F}
	=: \nabla_{\mathrm{b}}:
		\Omega_{\mathrm{b}}^{\bullet}
		\longrightarrow
		\Omega_{\mathrm{b}}^{\bullet + 1},
\end{equation}
where $\widetilde{\nabla}_{E}, \widetilde{\nabla}_{F}$ are the pullbacks of the respective connections to $T^{*} (\partial M)$. In local coordinates, it acts on forms $\omega \in \Omega_{\mathrm{b}}$ by
\[
	\nabla_{\mathrm{b}}\, \omega = d_{x', \xi'}\, \omega + [\alpha_{\mathrm{b}}, \omega],\qquad \alpha_{\mathrm{b}} = \begin{pmatrix}
	\alpha_{E} \otimes 1 & 0 \\ 0 & \alpha_{F}
	\end{pmatrix},
\]
where $\alpha_{E}$ and $\alpha_{F}$ are lifts of the local forms of the corresponding connections. Since these forms are pulled back from the base, the curvature $\theta_{\mathrm{b}} \in \Omega_{\mathrm{b}}^{2}$ is given by
\[
	(\nabla_{\mathrm{b}})^{2} \omega = \left[ \begin{pmatrix}
		\theta_{E} \otimes 1 & 0 \\ 0 & \theta_{F}
	\end{pmatrix}, \omega \right] \equiv [\theta_{\mathrm{b}}, \omega].
\]

On the boundary symbol algebra $\Sigma_{\mathrm{b}}$, we consider the \textit{regularized trace} (see~\cite{Fedosov, FedosovGolseLeichtnamSchrohe})
\begin{align*}
	\tr': \Sigma_{\mathrm{b}} & \longrightarrow C^{\infty} (T^{*}_{0} (\partial M)) \nonumber \\
	\begin{pmatrix}
		\Pi^{+} a + \Pi' g & c \\
		\Pi' b & q
	\end{pmatrix} & \longmapsto \Pi_{\xi_{n}}' \tr g(\xi_{n}, \xi_{n}) + \tr q.
\end{align*}
The map $\tr'$ is linear. Its value on commutators need not vanish, as we shall see below. The functional $\Pi'$ raises the degree of homogeneity by one, so for a boundary symbol $a_{\mathrm{b}}$ that is twisted homogeneous of order $m$, the function $\tr' (a_{\mathrm{b}})$ is homogeneous of degree $m$. By applying the regularized trace coefficientwise, we extend it to a linear map $\tr': \Omega_{\mathrm{b}}^{k} \rightarrow \Omega^{k} (T_{0}^{*} (\partial M))$ and define the functional
\begin{equation} \label{expr:int_reg_trace}
	\fint_{\mathrm{b}}: \Omega_{\mathrm{b}}^{2n-3} \longrightarrow \mathbb{C},\qquad \fint_{\mathrm{b}} \omega := 2\pi i \int_{S^{*} (\partial M)} \tr'(\omega),
\end{equation}
where $S^{*} (\partial M)\subset T^*_0(\partial M)$ is the unit cosphere bundle of the boundary.
\begin{proposition}
	The functional~\eqref{expr:int_reg_trace} is closed with respect to the derivation $\nabla_{\mathrm{b}}$.
\end{proposition}

\begin{proof}
Since the local connection $1$-form $\alpha_{\mathrm{b}}$ is pulled back from the base, for every form $\omega \in \Omega_{\mathrm{b}}^{2n-4}$ we have
\[
	\tr' (\nabla_{\mathrm{b}}\, \omega) = \tr' \left( d_{x', \xi'}\, \omega \right) + \tr' [\alpha_{\mathrm{b}}, \omega] = d \tr' \omega.
\]
Stokes' theorem now gives the desired closedness:
\begin{equation*}
	\fint_{\mathrm{b}} (\nabla_{\mathrm{b}}\, \omega) = 2\pi i \int_{S^{*} (\partial M)} \tr' (\nabla_{\mathrm{b}}\, \omega) = 2\pi i \int_{S^{*} (\partial M)} d \tr' (\omega) = 0.
\end{equation*}
\end{proof}

\noindent To specify the remaining objects of the generalized chain with coboundary, we recall the following
\begin{lemma}[see~\cite{Fedosov, BoltachevSavin}]
For any homogeneous elements $\omega_{1}, \omega_{2} \in \Omega_{\mathrm{b}}$ we have
\begin{equation} \label{expr:fedosov_commutator_formula}
	\tr' [\omega_{1}, \omega_{2}] = -i \Pi' \tr \left( \frac{\partial (\sigma (\omega_{1}))}{\partial \xi_{n}} \sigma (\omega_{2}) \right).
\end{equation}
\end{lemma}

\noindent Comparing~\eqref{expr:fedosov_commutator_formula} with~\eqref{eq:integrals_relation} leads us to introduce the following objects:
\begin{itemize}
	\item the curved algebra $(\delta\Omega_{\mathrm{b}}, \nabla_{\mathrm{b}}', \theta_{\mathrm{b}}') = (\partial\Omega_{\mathrm{int}}, \nabla_{\mathrm{int}}', \theta_{\mathrm{int}}')$;
	\item the homomorphism $r_{\delta}: \Omega_{\mathrm{b}} \rightarrow \delta\Omega_{\mathrm{b}}$ extending~\eqref{def:op_symb_map} to the entire algebra $\Omega_{\mathrm{b}}$. It assigns to each form $\omega_{\mathrm{b}} \in \Omega_{\mathrm{b}}$ its operator symbol $\omega = \sigma(\omega_{\mathrm{b}}) \in \delta\Omega_{\mathrm{b}}$;
	\item the differential $d_{\xi_{n}}: \delta\Omega_{\mathrm{b}}^{\bullet} \rightarrow \delta\Omega_{\mathrm{b}}^{\bullet + 1}$;
	\item the functional
	\begin{equation} \label{expr:coboundary_graded_trace}
		\fint_{\mathrm{b}}': \delta\Omega_{\mathrm{b}}^{2n-2} \rightarrow \mathbb{C},\qquad \fint_{\mathrm{b}}' \omega' = \int_{ \mathbb{R}_{\xi_{n}} \times S^{*} (\partial M) } \tr (\omega').
	\end{equation}
\end{itemize}
Here we orient the manifold $\mathbb{R}_{\xi_{n}} \times S^{*} (\partial M)$ by the form $d\xi_{n} \wedge \mu$, where $\mu$ is the volume form on $S^{*} (\partial M)$. Since the domain of integration in~\eqref{expr:coboundary_graded_trace} is noncompact, we must check convergence. By homogeneity, the coefficients of the integrand are of order $O(|\xi_{n}|^{-(n-1)})$ as $|\xi_{n}|\to\infty$. Thus the integral converges absolutely for $n \geq 3$. For $n=2$ we define the improper integral by
\begin{equation} \label{expr:low_dim_trace_regularization}
	\int_{ \mathbb{R}_{\xi_{n}} \times S^{*} (\partial M) } \tr (\omega') := \lim_{R \to +\infty} \int_{ \{ |\xi_{n}| \leq R \} \times S^{*} (\partial M) } \tr (\omega').
\end{equation}
For the integrals over $\{ R \leq |\xi_{n}| \leq R' \} \times S^{*}(\partial M)$ we then have, uniformly in $R' \geq R$,
\begin{align*}
	\int \tr(\omega') &= \int (\tr(\omega') (x', 1, \xi_{2}) - \tr(\omega') (x', -1, \xi_{2}))\, dx' d\xi_{2} \\
	&= \int O\left( (1 + |\xi_{2}|)^{-2} \right)\, d\xi_{2} dx' = O(R^{-1}).
\end{align*}
The Cauchy criterion gives the existence of the limit in~\eqref{expr:low_dim_trace_regularization}. We are now ready to prove the following
\begin{lemma}
	The tuple $\mathcal{C}^{2n-3}_{\mathrm{b}} = \left( \Omega_{\mathrm{b}}, \nabla_{\mathrm{b}}, \theta_{\mathrm{b}}, \delta\Omega_{\mathrm{b}}, \nabla_{\mathrm{b}}', \theta_{\mathrm{b}}', r_{\delta}, \rho_{\mathrm{b}}, \fint_{\mathrm{b}}, \fint_{\mathrm{b}}' \right)$ defines a generalized chain with coboundary of dimension $2n-3$ over the boundary symbol algebra $\Sigma_{\mathrm{b}}$.
\end{lemma}

\begin{proof}
	The local expressions for the connections $\nabla_{\mathrm{b}}$ and $\nabla_{\mathrm{b}}'$ give, for every form $\omega \in \Omega_{\mathrm{b}}$,
	\begin{equation*}
	\begin{aligned}
		(\nabla_{\mathrm{b}}'r_{\delta} - r_{\delta}\nabla_{\mathrm{b}})\omega &= \left( d_{x', \xi'} r_{\delta} (\omega) + d_{\xi_{n}} r_{\delta} (\omega) + [\alpha_{E}, r_{\delta} (\omega)] \right) \\
		&- r_{\delta} \left(d_{x', \xi'}\, \omega + \left[\begin{pmatrix}
			\alpha_{E} \otimes 1 & 0 \\ 0 & \alpha_{F}
		\end{pmatrix}, \omega\right]\right) = d_{\xi_{n}} r_{\delta} (\omega).
	\end{aligned}
	\end{equation*}
	Moreover, the explicit formulas for the curvatures give $r_{\delta} (\theta_{\mathrm{b}}) = \theta_{\mathrm{b}}'$.
	
	Since forms in $r_{\delta} (\Omega_{\mathrm{b}}) \subset \delta\Omega_{\mathrm{b}}$ contain no $d\xi_{n}$, the functional~\eqref{expr:coboundary_graded_trace} vanishes on $r_{\delta} (\Omega_{\mathrm{b}})$. Furthermore, the two-sided ideal $I \subset \delta\Omega_{\mathrm{b}}$ generated by $d_{\xi_{n}} ( r_{\delta}( \Omega_{\mathrm{b}}) ) \subset \delta\Omega_{\mathrm{b}}$ satisfies $I^{2} = 0$. Closedness follows from $\tr \nabla_{\mathrm{b}}' = d\tr$, and the trace property is immediate.
	
	It remains to derive~\eqref{eq:integrals_relation} from~\eqref{expr:fedosov_commutator_formula}. Since all the integrals involved converge, as shown above, for any elements $a \in \Omega_{\mathrm{b}}^{0}$ and $\omega \in \Omega_{\mathrm{b}}^{2n-3}$ we have
	\begin{align*}
		\fint_{\mathrm{b}} [a, \omega] &= 2\pi i \int_{S^{*} (\partial M)} \tr' [a, \omega] = 2\pi \int_{S^{*} (\partial M)} \Pi' \tr \left( \frac{\partial r_{\delta} (a)}{\partial \xi_{n}} r_{\delta} (\omega) \right) \\
		&= \int_{S^{*} (\partial M) } \int_{\mathbb{R}_{\xi_{n}}} \tr \left( d_{\xi_{n}} r_{\delta} (a) \cdot r_{\delta} (\omega) \right) = \fint_{\mathrm{b}}' \nabla_{\mathrm{b}}' r_{\delta} (a) \cdot r_{\delta} (\omega).
	\end{align*}
\end{proof}

As observed in Section~\ref{sec:chain with coboundary}, to each generalized chain with coboundary one can associate a generalized cycle, its coboundary. Here it is the tuple (compare with the generalized cycle $\partial\mathcal{C}_{\mathrm{int}}^{2n-1}$)
\[
	\delta\mathcal{C}^{2n-3}_{\mathrm{b}} = \left(
		\delta\Omega_{\mathrm{b}}, \nabla_{\mathrm{b}}', \theta_{\mathrm{b}}',
		\rho_{\mathrm{b}}' = r_{\delta} \circ \rho_{\mathrm{b}},
		\fint_{\mathrm{b}}'
	\right).
\]

\subsection{Formulas for cyclic cocycles}
Let $\pi_{\mathrm{int}}: \Sigma \rightarrow \Sigma_{\mathrm{int}}$ and $\pi_{\mathrm{b}}: \Sigma \rightarrow \Sigma_{\mathrm{b}}$ denote the natural projections. We define the sequence of cochains $\Phi = \Phi(\nabla_{E}, \nabla_{F}) \in CC^{\text{odd}} (\Sigma)$ by
\begin{equation} \label{eq:bdm_symb_cocycle}
	\Phi = \pi_{\mathrm{int}}^{*} \Ch (\mathcal{C}_{\mathrm{int}}^{2n-1}) + \pi_{\mathrm{b}}^{*} \Ch (\mathcal{C}_{\mathrm{b}}^{2n-3}),
\end{equation}
where $\pi_{\mathrm{int}}^{*}: CC^{k}(\Sigma_{\mathrm{int}}) \rightarrow CC^{k}(\Sigma)$ and $\pi_{\mathrm{b}}^{*}: CC^{k}(\Sigma_{\mathrm{b}}) \rightarrow CC^{k}(\Sigma)$ are the induced maps on cochains.

\begin{theorem}
	The cochain $\Phi$ defined by~\eqref{eq:bdm_symb_cocycle} satisfies
	\begin{equation} \label{eq:cyclic_cocycle_bdm_identity}
		(b^{*} + B^{*}) \Phi = 0,
	\end{equation}
	and hence defines a class $[\Phi(\nabla_{E}, \nabla_{F})] = [\Phi] \in HP^{\text{odd}}(\Sigma)$ in the periodic cyclic cohomology of the Boutet de Monvel symbol algebra $\Sigma$. This class is independent of the choice of connections.
\end{theorem}

\begin{proof}
\proofstep{1}
	By Theorem~\ref{th:Gorokhovsky} and Lemma~\ref{lemma:cocycle_identity}, we have
	\begin{equation*}
		(b^{*} + B^{*}) \Ch(\mathcal{C}_{\mathrm{int}}^{2n-1}) = \Ch(\partial\mathcal{C}_{\mathrm{int}}^{2n-1}),\qquad (b^{*} + B^{*}) \Ch(\mathcal{C}_{\mathrm{b}}^{2n-3}) = -\Ch(\delta\mathcal{C}_{\mathrm{b}}^{2n-3}),
	\end{equation*}
	so the equality~\eqref{eq:cyclic_cocycle_bdm_identity} is equivalent to the following equality of characters:
	\[
		\pi_{\mathrm{int}}^{*}
		\Ch(\partial\mathcal{C}_{\mathrm{int}}^{2n-1})
		=
		\pi_{\mathrm{b}}^{*}
		\Ch(\delta\mathcal{C}_{\mathrm{b}}^{2n-3}).
	\]

	\noindent To prove this, observe that both characters factor through the algebra $\Sigma_{\mathrm{int}}|_{\partial M}$ of restrictions of interior symbols to the boundary. The generalized cycles $\partial \mathcal{C}_{\mathrm{int}}$ and $\delta\mathcal{C}_{\mathrm{b}}$ have the same curved algebra and homomorphism, but their functionals differ. Thus, by the explicit character formula~\eqref{expr:chain_character}, it suffices to show
	\begin{equation} \label{eq:char_diff}
		\int_{\partial(S^{*}M)} \omega
		=
		\int_{ \mathbb{R}_{\xi_{n}} \times S^{*}(\partial M)} \omega
	\end{equation}
	for every form $\omega \in \Omega^{2n-2}(\partial(T^{*}_{0}M))$ occurring in the character formula.
	
	Consider the radial projection $p: \partial(T^{*}_{0} M) \rightarrow \partial(S^{*}M)$. Since the interior symbols are homogeneous of degree zero in the cotangent variables and the connection is pulled back from the base, we have
	\[
		\omega = p^{*} \left( \omega|_{\partial(S^{*}M)} \right).
	\]
	The restriction of the map $p$ to the cylinder $\mathbb{R}_{\xi_{n}} \times S^{*}(\partial M)$ is an orientation-preserving diffeomorphism onto $\partial(S^{*}M) \setminus N$, where $N = \left\{ (x', \xi', \xi_{n}) \in \partial(S^{*} M) \mid \xi' = 0 \right\}$.
	Since $\omega$ is smooth on $\partial(S^{*}M)$ and the submanifold $N$ has measure zero, the change-of-variables formula gives
	\begin{align*}
		\int_{\partial(S^{*}M)} \omega = \int_{\partial(S^{*}M) \setminus N} \omega = \int_{\mathbb{R}_{\xi_{n}} \times S^{*}(\partial M)} p^{*} \left( \omega|_{\partial(S^{*} M)} \right) = \int_{\mathbb{R}_{\xi_{n}} \times S^{*}(\partial M)} \omega.
	\end{align*}
	This proves~\eqref{eq:char_diff} and hence~\eqref{eq:cyclic_cocycle_bdm_identity}.

\proofstep{2}
	Choose another pair of connections $(\nabla_{E, 1}, \nabla_{F, 1})$, and denote the original pair by $(\nabla_{E, 0}, \nabla_{F, 0})$. Introduce the following $1$-forms $\eta_{E} = \nabla_{E, 1} - \nabla_{E, 0} \in \Omega^{1}(M, \End E)$ and $\eta_{F} = \nabla_{F, 1} - \nabla_{F, 0} \in \Omega^{1}(\partial M, \End F)$, pull them back to the corresponding cotangent bundles and consider the forms
	\begin{equation*}
		\eta_{\mathrm{int}} = \pi^{*} \eta_{E} \in \Omega_{\mathrm{int}}^{1} \qquad \text{and}\qquad \eta_{\mathrm{b}} = \pi_{1}^{*} \begin{pmatrix}
			\eta_{E}|_{\partial M} \otimes 1 & 0 \\
			0 & \eta_{F}
		\end{pmatrix} \in \Omega_{\mathrm{b}}^{1}.
	\end{equation*}
	Since the operator symbol of $\eta_{\mathrm{b}}$ is independent of $\xi_{n}$, the conditions \eqref{eq:gcwc_transgression_conditions} are satisfied, and we define as in Subsections~\ref{subsec:transgression_gc} and~\ref{subsec:transgression_gcwc} the tuples $\widehat{\mathcal{C}}_{\mathrm{int}}^{2n}$ and $\widehat{\mathcal{C}}_{\mathrm{b}}^{2n-2}$ and the sequence of cochains
	\begin{equation*}
		\widehat{\Phi}
		= \pi_{\mathrm{int}}^{*} \Phi \left( \widehat{\mathcal{C}}_{\mathrm{int}}^{2n} \right)
		+ \pi_{\mathrm{b}}^{*} \Phi \left( \widehat{\mathcal{C}}_{\mathrm{b}}^{2n-2} \right)
		\in CC^{\text{ev}} (\Sigma).
	\end{equation*}
	By Corollaries~\ref{corol:gc_char_variation_identity} and~\ref{corol:gcwc_char_variation_identity},
	\begin{align*}
		(b^{*} + B^{*}) \widehat{\Phi}
		= &-\pi_{\mathrm{int}}^{*} \Ch \left( \widehat{\partial\mathcal{C}}_{\mathrm{int}}^{2n} \right)
		+ \pi_{\mathrm{int}}^{*} \Ch \left( \mathcal{C}_{\mathrm{int}, 1}^{2n-1} \right)
		- \pi_{\mathrm{int}}^{*} \Ch \left( \mathcal{C}_{\mathrm{int}, 0}^{2n-1} \right) \\
		&+ \pi_{\mathrm{b}}^{*} \Ch \left( \widehat{\delta\mathcal{C}}_{\mathrm{b}}^{2n-2} \right)
		+ \pi_{\mathrm{b}}^{*} \Ch \left( \mathcal{C}_{\mathrm{b}, 1}^{2n-3} \right)
		- \pi_{\mathrm{b}}^{*} \Ch \left( \mathcal{C}_{\mathrm{b}, 0}^{2n-3} \right).
	\end{align*}

	\noindent Applying the argument of Step~1 to the radial projection
	extended trivially in the variable $t$, we obtain the equality of the characters $\pi_{\mathrm{int}}^{*} \Ch \left( \widehat{\partial\mathcal{C}}_{\mathrm{int}}^{2n} \right)$ and $\pi_{\mathrm{b}}^{*} \Ch \left( \widehat{\delta\mathcal{C}}_{\mathrm{b}}^{2n-2} \right)$, which implies
	\begin{equation*}
		(b^{*} + B^{*}) \widehat{\Phi} = \Phi_{1} - \Phi_{0},
	\end{equation*}
	where $\Phi_{j} = \Phi(\nabla_{E,j}, \nabla_{F,j})$, $j=0,1$. This proves the required independence.
\end{proof}

We now give explicit expressions for the cochains~\eqref{eq:bdm_symb_cocycle} in several examples. For brevity we omit the subscripts on symbols, connections, and curvatures. In each integral the domain specifies the curved algebra to which they belong.

\noindent \textbf{Example 1.} If $\theta_{E} = 0$ and $\theta_{F} = 0$, then at most two cochains are nonzero:
\begin{align*}
	\Phi^{2n-1}(a_{0}, a_{1}, \ldots, a_{2n-1}) = \frac{1}{(2n-1)!}
	&\int_{S^{*} M} \tr \left( a_{0} \nabla a_{1} \cdots \nabla a_{2n-1} \right) \\
	\Phi^{2n-3}(a_{0}, a_{1}, \ldots, a_{2n-3}) = \frac{2\pi i}{(2n-2)!}
	&\int_{S^{*} (\partial M)} \tr' \left( a_{0} \nabla a_{1} \cdots \nabla a_{2n-3} \right) \\
		+ \frac{2\pi i}{(2n-2)!} \sum_{j=1}^{2n-3} &\int_{S^{*} (\partial M)} \tr' \left( \nabla a_{2n-2-j} \cdots a_{0} \cdots \nabla a_{2n-3-j} \right).
\end{align*}
For trivial bundles integration by parts gives the formulas from~\cite{BoltachevSavin}.

\noindent \textbf{Example 2 (\boldmath$n = 2$).} In this case only two components of $\Phi$ can be nonzero. The first is
\begin{align*}
	\Phi^{3}(a_{0}, a_{1}, a_{2}, a_{3}) = \frac{1}{3!} \int_{S^{*} M} \tr \left( a_{0} \nabla a_{1} \nabla a_{2} \nabla a_{3} \right).
\end{align*}
The boundary symbol makes no contribution to this cochain, since $\dim S^{*} (\partial M) = 1$ and the corresponding form has higher degree. The second cochain is
\begin{align*}
	\Phi^{1}(a_{0}, a_{1}) =
	-\frac{1}{2!} \int_{S^{*} M} \tr \left( a_{0} \cdot\theta\cdot \nabla a_{1} + a_{0} \nabla a_{1} \cdot\theta \right)
	+ \frac{2 \pi i}{2!} \int_{\partial M} \tr' \left( a_{0} \nabla a_{1} + \nabla a_{1} a_{0} \right) \big|_{\xi = -1}^{\xi = 1}.
\end{align*}
In the second term we used the diffeomorphism $S^{*} (\partial M) \cong \partial M \times \{ -1, 1 \}$.

\noindent \textbf{Example 3 (\boldmath$n = 3$).} As in the preceding case, the cochain of highest degree is given by
\[
	\Phi^{5}(a_{0}, a_{1}, a_{2}, a_{3}, a_{4}, a_{5}) = \frac{1}{5!} \int_{S^{*} M} \tr \left( a_{0} \nabla a_{1} \nabla a_{2} \nabla a_{3} \nabla a_{4} \nabla a_{5} \right).
\]

For the degree-three component $\Phi^{3}$, we write the contributions of the interior and boundary symbols separately. The interior symbol contribution is
\begin{align*}
	\Phi_{\mathrm{int}}^{3}(a_{0}, a_{1}, a_{2}, a_{3}) =
	&-\frac{1}{4!} \int_{S^{*} M} \big[
		\tr \left( a_{0} \cdot\theta\cdot \nabla a_{1} \nabla a_{2} \nabla a_{3} \right)
		+ \tr \left( a_{0}\nabla a_{1} \cdot\theta\cdot \nabla a_{2} \nabla a_{3} \right)
	\big] \\
	&-\frac{1}{4!} \int_{S^{*} M} \big[
		\tr \left( a_{0} \nabla a_{1} \nabla a_{2} \cdot\theta\cdot \nabla a_{3} \right)
		+ \tr \left( a_{0} \nabla a_{1} \nabla a_{2} \nabla a_{3} \cdot \theta \right)
	\big],
\end{align*}
and the boundary symbol contribution is
\begin{align*}
	\Phi_{\mathrm{b}}^{3}(a_{0}, a_{1}, a_{2}, a_{3})
	&= \frac{2\pi i}{4!} \int_{S^{*} (\partial M)} \big[
		\tr'\left(a_{0} \nabla a_{1} \nabla a_{2} \nabla a_{3}\right)
		+
		\tr'\left(\nabla a_{3}\, a_{0} \nabla a_{1} \nabla a_{2}\right)
	\big] \\
	&+ \frac{2\pi i}{4!} \int_{S^{*} (\partial M)} \big[
		\tr'\left(\nabla a_{2} \nabla a_{3}\, a_{0} \nabla a_{1}\right)
		+
		\tr'\left(\nabla a_{1} \nabla a_{2} \nabla a_{3}\, a_{0}\right)
	\big].
\end{align*}

\noindent Finally, the degree-one component is given by
\begin{align*}
	\Phi^{1}(a_{0}, a_{1}) =
	&-\frac{2\pi i}{3!} \int_{S^{*} (\partial M)} \big[
		\tr'\left(\theta \cdot a_{0} \nabla a_{1} + \theta \cdot \nabla a_{1} a_{0} \right)
		+
		\tr'\left(a_{0} \cdot\theta\cdot \nabla a_{1} + \nabla a_{1} \cdot\theta\cdot a_{0} \right)
	\big] \\
	&- \frac{2\pi i}{3!} \int_{S^{*} (\partial M)}
		\tr'\left(a_{0} \nabla a_{1} \cdot\theta + \nabla a_{1} a_{0} \cdot\theta\right).
\end{align*}
The interior symbol makes no contribution here, since every corresponding term contains two curvature factors pulled back from the base. Such terms vanish because their total degree in the base variables exceeds the dimension of $M$.

\subsection{The Todd class and the topological index}
In this subsection we allow finite linear combinations of generalized chains whose dimensions have the same parity. The same convention applies to generalized chains with coboundary. The character of such a chain is the corresponding linear combination of characters. When integrating an inhomogeneous differential form, we integrate the component whose degree equals the dimension of the domain of integration.

Consider the Todd form of the complexified cotangent bundle $T^{*}M \otimes \mathbb{C}$ associated with the Levi-Civita connection (see, for example,~\cite{Fedosov}) and its decomposition by degree:
\[
	\mathrm{Td} = \mathrm{Td} \left( T^{*}M \otimes \mathbb{C} \right) = \sum_{j \geq 0} \mathrm{Td}_{2j} \in \Omega^{\text{ev}}(M).
\]
Define the \textit{normalized Todd form} by
\[
	\Td = -\sum_{j \geq 0} (2\pi i)^{j - n}\, \mathrm{Td}_{2j} \in \Omega^{\text{ev}}(M).
\]
We will use the same notation for the Todd form and its pullbacks to the corresponding cotangent bundles. Using the normalized Todd form, we construct the following generalized chain over the interior symbol algebra $\Sigma_{\mathrm{int}}$:
\[
	\mathcal{T}_{\mathrm{int}} = \left(
		\Omega_{\mathrm{int}}, \nabla_{\mathrm{int}}, \theta_{\mathrm{int}},
		\partial\Omega_{\mathrm{int}}, \nabla_{\mathrm{int}}', \theta_{\mathrm{int}}',
		r_{\partial}, \rho_{\mathrm{int}},
		\fint_{\mathrm{int}}^{\Td}
	\right).
\]
All the objects are as before, except for the graded trace, which is now defined by
\begin{align*}
	\fint_{\mathrm{int}}^{\Td}:
	\Omega_{\mathrm{int}} \longrightarrow \mathbb{C},
	\qquad
	\fint_{\mathrm{int}}^{\Td} \omega = \int_{S^{*} M} (\tr \omega) \cdot \Td.
\end{align*}

\noindent For $\omega|_{\partial(S^{*}M)} = 0$, using the identity $\tr \nabla_{\mathrm{int}} = d\tr$ and the closedness of the Todd form, we have
\begin{align*}
	\fint_{\mathrm{int}}^{\Td} (\nabla_{\mathrm{int}}\, \omega)
	& = \int_{S^{*} M} \tr (\nabla_{\mathrm{int}}\, \omega)
		\cdot \Td 
	= \int_{S^{*} M} d\left( \tr(\omega)
		\cdot \Td \right) = 0.
\end{align*}

Similarly, we define a generalized chain with coboundary by
\[
	\mathcal{T}_{\mathrm{b}} = \left(
		\Omega_{\mathrm{b}}, \nabla_{\mathrm{b}}, \theta_{\mathrm{b}},
		\delta\Omega_{\mathrm{b}}, \nabla_{\mathrm{b}}', \theta_{\mathrm{b}}',
		r_{\delta}, \rho_{\mathrm{b}},
		\fint_{\mathrm{b}}^{\Td}, {\fint_{\mathrm{b}}'}^{\Td}
	\right),
\]
where the functionals are given by
\begin{align*}
	\fint_{\mathrm{b}}^{\Td}: \Omega_{\mathrm{b}} \longrightarrow \mathbb{C},
	\qquad
	\fint_{\mathrm{b}}^{\Td} \omega
	&= 2 \pi i \int_{S^{*} (\partial M)}
		\tr' (\omega) \cdot
		\Td|_{\partial M}, \\
	{\fint_{\mathrm{b}}'}^{\Td}: \delta\Omega_{\mathrm{b}} \longrightarrow \mathbb{C},
	\qquad
	{\fint_{\mathrm{b}}'}^{\Td} \omega'
	&= \int_{  \mathbb{R}_{\xi_{n}} \times S^{*} (\partial M) }
		\tr (\omega') \cdot
		\Td|_{\partial M}.
\end{align*}

\noindent The axioms of a generalized chain and of a generalized chain with coboundary are verified as in the preceding subsections, using the closedness of the Todd form. Applying the results of the preceding subsection gives the following corollary.
\begin{corollary}
	The sequence of cochains $\Phi_{\Td} \in CC^{\mathrm{odd}}(\Sigma)$ defined by
	\begin{equation*}
		\Phi_{\Td} =
		\pi_{\mathrm{int}}^{*} \Ch \left( \mathcal{T}_{\mathrm{int}} \right)
		+ \pi_{\mathrm{b}}^{*} \Ch \left( \mathcal{T}_{\mathrm{b}} \right)
	\end{equation*}
	determines a class $\left[ \Phi_{\Td} \right] \in HP^{\mathrm{odd}}(\Sigma)$, independent of the choice of the pair of connections $(\nabla_{E}, \nabla_{F})$.
\end{corollary}

For an invertible element $a \in \Sigma$, let $[a] \in K_{1}(\Sigma)$ denote its class in the $K$-theory of $\Sigma$.
\begin{definition}
	The Chern--Connes pairing~\eqref{eq:pairing1}
	\begin{equation*}
		\langle [\Phi_{\Td}], [a] \rangle = \sum_{k = 0}^{n-1} (-1)^{k} k!\, \Phi_{\Td}^{2k + 1} (a^{-1}, a, \ldots, a^{-1}, a)
	\end{equation*}
	is called the \textit{topological index} of the invertible element $a \in \Sigma$.
\end{definition}

The topological index defines a group homomorphism $K_{1}(\Sigma) \rightarrow \mathbb{C}$. For an elliptic symbol $a \in \Sigma$ the corresponding Boutet de Monvel operator
\[
	\operatorname{Op}(a): L^{2}(M, E) \oplus L^{2}(\partial M, F) \longrightarrow L^{2}(M, E) \oplus L^{2}(\partial M, F)
\]
is Fredholm. One can show that Fedosov's index formula~\cite{Fedosov} takes the form
\[
	\operatorname{ind} \operatorname{Op}(a) = \langle [\Phi_{\Td}], [a] \rangle.
\]

\textbf{Funding.} The work of the second author was supported by the
Ministry of Science and Higher Education of the
Russian Federation under the state assignment
(project FSSF-2026-0013).

\end{document}